\documentclass[11pt,a4paper]{amsart}
\usepackage[utf8]{inputenc}
\usepackage[T1,OT1]{fontenc}
\usepackage{lmodern}
\DeclareTextFontCommand{\code}{\fontencoding{T1}\ttfamily}
\usepackage{amsmath,amssymb,amsthm,mathtools}
\usepackage[margin=26mm]{geometry}
\usepackage{microtype}
\usepackage{booktabs}
\usepackage[hidelinks]{hyperref}
\allowdisplaybreaks
\newtheorem{thm}{Theorem}[section]
\newtheorem{lem}[thm]{Lemma}
\newtheorem{prop}[thm]{Proposition}
\newtheorem{cor}[thm]{Corollary}
\newtheorem{conj}[thm]{Conjecture}
\theoremstyle{definition}
\newtheorem{defn}[thm]{Definition}
\theoremstyle{remark}
\newtheorem{rem}[thm]{Remark}
\newcommand{\F}{\mathbb F}
\newcommand{\K}{\overline{\mathbb F}_p}
\newcommand{\ord}{\operatorname{ord}}

\newcommand{\B}{\mathcal B}
\newcommand{\C}{\mathcal C}
\newcommand{\V}{\mathcal V}

\makeatletter
\def\@settitle{\begin{center}\baselineskip14pt\relax\bfseries\@title\end{center}}
\makeatother
\title[Connectivity of Markoff graphs modulo primes]{CONNECTIVITY OF MARKOFF GRAPHS MODULO PRIMES}
\author{Enrico Jabara}
\date{}
\hypersetup{pdftitle={Connectivity of Markoff graphs modulo primes},pdfauthor={Enrico Jabara}}
\subjclass[2020]{11D25, 11T06, 05C25}
\keywords{Markoff graphs, strong approximation, fractional divisor covers, Wronskians in positive characteristic}
\begin{document}
	\begingroup\setbox0=\hbox{$x$}\endgroup
	\begin{abstract}
		We prove Baragar's conjecture that, for every prime $p\ge5$, every nonzero solution of $x^2+y^2+z^2=xyz$ over $\F_p$ can be reached from $(3,3,3)$ by the three Vieta involutions. We treat two overlapping ranges. For $p\ge3\cdot10^{67}$ we bound several rotation orbits simultaneously by means of a Wronskian on a rational curve. We combine this estimate with a fractional divisor cover and a Fourier bound for a truncated divisor sum. For $5\le p\le10^{68}$ we derive congruence restrictions on a possible exceptional prime from orbit sums in characteristic $p$. Exact rank calculations for $44$ auxiliary primes, a Chinese remainder sieve and a direct search on small graphs complete the proof. A triangular reduction cuts the number of columns in the largest rank test from $794$ to $99$.
	\end{abstract}
	\maketitle
	\setcounter{tocdepth}{1}
	\tableofcontents
	
	\newcommand{\partheading}[1]{\par\bigskip\phantomsection\addcontentsline{toc}{section}{\protect\textbf{#1}}\begin{center}\large\bfseries #1\end{center}\medskip}
	\clearpage
	\partheading{Part I. The large-prime range}
	\section{Introduction}
	
	Starting from $(1,1,1)$, one obtains every positive integral solution of the classical Markoff equation $a^2+b^2+c^2=3abc$ by repeatedly replacing one coordinate by the other root of the corresponding quadratic. Over a finite field the same involutions make sense, but the descent in height that proves this assertion over the integers is no longer available.
	
	For a prime $p>3$ we use the coordinates $(x,y,z)=(3a,3b,3c)$ and put
	\[
	X^*(p)=\{(x,y,z)\in\F_p^3:x^2+y^2+z^2=xyz\}\setminus\{(0,0,0)\}.
	\]
	The three Vieta involutions
	\[
	\begin{aligned}
		R_x(x,y,z)&=(yz-x,y,z),\\
		R_y(x,y,z)&=(x,xz-y,z),\\
		R_z(x,y,z)&=(x,y,xy-z)
	\end{aligned}
	\]
	define the edges of the Markoff graph on $X^*(p)$. We include vertices with one zero coordinate. We use coordinate permutations and double sign changes as symmetries in the proof, but neither operation defines additional edges.
	
	Chen \cite[p.~307]{Chen} traces the strong approximation conjecture to \S~V.3 of Baragar's thesis \cite{Baragar}. We state it here for positive integral triples.
	
	\begin{conj}[Baragar]\label{conj:baragar}
		For every prime $p\ge5$ the orbit of $(3,3,3)$ under the three Vieta involutions is $X^*(p)$.
	\end{conj}
	
	The change of coordinates commutes with the corresponding involutions. Every sequence of moves starting at $(3,3,3)$ lifts to one on positive integral triples. Indeed, the product of the two roots in any coordinate is the sum of the squares of the other two. Thus the orbit in the conjecture is precisely the image of the positive integral solutions under scaling and reduction modulo $p$.
	
	The author first became fascinated by this problem while reviewing the paper of Bourgain, Gamburd and Sarnak \cite{BGS} for \emph{Mathematical Reviews}. His interest deepened when, around the same time, he read Joseph H. Silverman's beautifully written survey \cite{Silverman}.
	
	We prove the conjecture by combining the following two results.
	
	\begin{thm}[Large primes]\label{thm:main}
		For every prime $p\ge3\cdot10^{67}$ the three Vieta involutions act transitively on $X^*(p)$.
	\end{thm}
	
	\begin{thm}[Finite range]\label{thm:finite}
		For every prime $5\le p\le10^{68}$ the three Vieta involutions act transitively on $X^*(p)$.
	\end{thm}
	
	The two ranges overlap. The proofs share the elementary geometry of rotations developed in Section~\ref{sec:group}. The large-prime bound is independent of the rank calculations in Part~II.
	
	\subsection*{Earlier work}
	Bourgain, Gamburd and Sarnak \cite{BGS} exploit the action of a rotation on a conic fibre. On a nonparabolic fibre the corresponding eigenvalue belongs to a cyclic group of order $p-1$ or $p+1$. The order of that eigenvalue determines how many points can be reached by keeping one coordinate fixed. Their small-complement estimate, combined with Chen's divisibility theorem \cite{Chen}, gives connectivity for all sufficiently large primes. Martin \cite{Martin} gives an elementary proof of divisibility. We apply his argument to the sign classes in the complement of the main orbit, after proving that this complement is invariant under double sign changes.
	
	Eddy, Fuchs, Litman, Martin and Tripeny \cite[Theorem~1.4]{EFLMT} cover the possible orders by maximal divisors. For the classical graph they state the threshold $(863\#)(53\#)(13\#)(7\#)(5\#)3^3 2^5$, where $n\#$ is the product of primes at most $n$. Jiang \cite[Theorem~1.1]{Jiang} gives the bound $p>10^{180}$ on the essential locus of the surfaces $x^2+y^2+z^2-xyz=D$, $D\ne4$. At $D=0$ and $p\ge7$ this locus is $X^*(p)$, as recalled in \cite[p.~2]{Jiang}. We use his choice of a primitive target torus and his multiplicative fractional cover.
	
	Tang \cite{Tang} states the ranges $5\le p\le10^{84}$ and $p\ge10^{151}$ for the classical graph. We use his rational quotient in Part~I and his approach to finite-field relations in Part~II. Neither of his numerical bounds is used in the proof.
	
	\subsection*{The large-prime argument}
	Write $\C$ for the orbit containing the primitive fibres under the group enlarged by coordinate permutations. If its complement is nonempty, it contains at least $p$ classes under double sign changes. We bound their number in terms of the largest order $d$ of a squared eigenvalue occurring there.
	
	On the rational quotient of Tang \cite[Section~9]{Tang} there are four boundary valuations. For a Laurent monomial with exponents $i,j$ they give the four expressions $\pm ti\pm ej$. A translate of the diamond $t|i|+e|j|\le R$ controls all four simultaneously. The Wronskian in Section~\ref{sec:wronskian} yields the common-zero estimate
	\[
	G\le 3(2H_0^2te)^{1/3}+H_0-1/7
	\qquad\text{when}\qquad 44H_0t^2e^2\le p^3 .
	\]
	Here $H_0$ counts selected rotation orbits on a fibre modulo double sign changes, $t$ is their common length and $e$ is a target exponent. A separate estimate for a single orbit permits the preliminary bound on $d$ even when the displayed restriction fails.
	
	Exchanging two coordinates before summing the fibre bounds gives a sharper estimate for small target orders. We modify Jiang's weights by oscillatory terms, verify their positivity after inversion, and estimate the resulting truncated divisor sum by a Fourier majorant on the logarithmic scale. After eliminating $d$, we are left with a single inequality whose validity at the endpoint suffices by monotonicity. Appendix~\ref{app:cert} gives the rational bounds needed at the endpoint. Appendix~\ref{sec:cz} treats a related genus-one estimate separately.
	
	\subsection*{The finite argument}
	Martin's rank method \cite{MartinRank} turns relations on orbits into congruence restrictions. We give the single-prime version required here, working on the surface over $\F_p$ throughout. Section~\ref{sec:rank} derives the relations from the rotation eigenvectors, proves the upper-coefficient formula by constant terms, and fills the remaining degrees by interpolation. The last step uses the number of distinct squared traces whose whole fibre is a single rotation orbit. It also removes the auxiliary sign symmetries.
	
	For each auxiliary prime $\ell$ we use four levels $\ell,2\ell,3\ell,4\ell$. Section~\ref{sec:compress} exhibits a triangular part invertible in every required characteristic. Section~\ref{sec:integer} gives the integer tests and explains how one extra row determines the gcd of an entire family of maximal minors. We combine the $44$ congruence restrictions in Section~\ref{sec:sieve}, allowing either sign at each prime. The ancillary programs separate the arithmetic comparisons of Part~I, the ranks, the congruence sieve and the small graphs.
	
	\section{Rotations, signs and orbit sizes}\label{sec:group}
	
	\subsection*{The groups acting on the surface}
	Fix a prime $p>3$. We shall use the rotations of
	Bourgain, Gamburd and Sarnak \cite[Section~2]{BGS}, which involve coordinate permutations. Write
	\[
	\Gamma=\langle R_x,R_y,R_z\rangle,\qquad
	H=\langle\Gamma,S_3\rangle.
	\]
	Conjugation by a coordinate permutation permutes the three Vieta involutions, so $\Gamma$ is normal in $H$ and $H=\Gamma S_3$. Since $S_3$ fixes $P=(3,3,3)\in X^*(p)$, we have
	\[
	HP=\Gamma P.
	\]
	It therefore suffices to prove transitivity of $H$.
	
	We shall also count points up to the action of the group
	\[
	\V=\{(x,y,z)\mapsto(\epsilon_1x,\epsilon_2y,\epsilon_3z):
	\epsilon_i\in\{1,-1\},\ \epsilon_1\epsilon_2\epsilon_3=1\}.
	\]
	Each $R_i$ commutes with $\V$, since the product of any two of the
	signs is the third. Coordinate permutations normalize $\V$, hence so
	does $H$. We keep $\V$ separate from $H$. To count sign classes in
	a union of $H$-orbits, we shall prove that the union in question
	is $\V$-invariant.
	
	The following form of Chen's divisibility theorem \cite{Chen} uses
	Martin's elementary argument \cite{Martin}. The factor four for the
	complement of the main orbit occurs in \cite[Lemma~2.2]{EFLMT}
	and \cite[Lemma~2.1 and Proposition~2.3]{Tang}.
	
	\begin{lem}\label{lem:div}
		Let $B\subseteq X^*(p)$ be $\Gamma$-invariant. Then $p\mid |B|$.
		If $B$ is also $\V$-invariant, then $4p\mid |B|$. In the latter
		case, a nonempty $B$ satisfies
		\[
		|B|\ge 4p,\qquad |B/\V|\ge p.
		\]
	\end{lem}
	\begin{proof}
		Set $f_x=x/(yz)$ when $yz\ne0$ and $f_x=1/2$ otherwise. Define
		$f_y,f_z$ by cyclic permutation. In $\F_p$ we have
		\[
		f_x+f_y+f_z=1,\qquad f_i+f_i\circ R_i=1\quad(i=x,y,z).
		\]
		For the first identity divide the Markoff equation by $xyz$
		whenever possible. If one coordinate vanishes, the other two are
		nonzero, so the three values are $0,1/2,1/2$ in some order.
		For the second identity use the formula for $R_i$, observing that
		it leaves the denominator of $f_i$ unchanged even when it vanishes.
		
		Since $R_i$ permutes $B$, the second identity gives
		$2\sum_{Q\in B}f_i(Q)=|B|$. Summing over $i$ and using the first
		identity gives $2|B|=3|B|$ in $\F_p$.
		If $B$ is $\V$-invariant, the functions are constant on sign classes and the involutions permute those classes. The same sums on $B/\V$ give $p\mid |B/\V|$. A nonidentity element of $\V$ can fix a point only if two coordinates vanish. Thus $\V$ acts freely and $|B|=4|B/\V|$.
	\end{proof}
	
	\subsection*{Orders and fibres}
	For $Q=p-1$ or $p+1$ write $T_Q$ for the split or nonsplit
	one-dimensional torus over $\F_p$, respectively. In multiplicative coordinates their groups of rational points are
	\[
	T_{p-1}(\F_p)=\F_p^\times,\qquad
	T_{p+1}(\F_p)=\{u\in\F_{p^2}^\times:u^{p+1}=1\}.
	\]
	Each $T_Q(\F_p)$ is cyclic of order $Q$.
	Call the traces $\pm2$ \emph{parabolic}. For any other $a\in\F_p$,
	the roots of $Z^2-aZ+1$ are distinct and inverse to one another.
	Choose one of them, $\lambda$. Frobenius fixes $\lambda$ or sends it to $\lambda^{-1}$, putting it in the split or nonsplit group above. Define the \emph{ordinary order} and \emph{semiorder} of
	$a$ by
	\[
	o(a)=\ord(\lambda),\qquad t(a)=\ord(\lambda^2).
	\]
	Both are independent of the choice of root. Replacing $a$ by $-a$ allows us to replace $\lambda$ by $-\lambda$, so $t(a)$ depends only on $a^2$.
	
	Following \cite[Section~9]{Tang}, we use the coprime half-moduli
	\[
	n_-=(p-1)/2,\qquad n_+=(p+1)/2.
	\]
	The semiorder divides one of them. It is at least two, with equality
	precisely for $a=0$. For $t>2$ the elements $\lambda^2$ of order $t$
	come in distinct inverse pairs. Since
	$a^2=\lambda^2+2+\lambda^{-2}$, there are at most $\varphi(t)/2$
	squared traces of semiorder $t$.
	
	The rotation
	\[
	\rho_x(a,y,z)=(a,z,az-y)
	\]
	is the composition of $R_y$ followed by the transposition of $y$
	and $z$. In particular $\rho_x\in H$ and $\rho_x^2\in\Gamma$.
	Fix $a\ne0,\pm2$. In the eigenbasis $(1,\lambda),(1,\lambda^{-1})$
	write $(y,z)=A(1,\lambda)+B(1,\lambda^{-1})$. Then
	\[
	y^2+z^2-ayz=-(a^2-4)AB.
	\]
	Thus on the fibre $x=a$ we may write
	\begin{equation}\label{eq:fibre}
		y=\alpha u+\beta u^{-1},\qquad
		z=\lambda\alpha u+\lambda^{-1}\beta u^{-1},\qquad
		\alpha\beta=\frac{a^2}{a^2-4}=:\kappa_a.
	\end{equation}
	Here $\kappa_a\notin\{0,1\}$. In the split case a rational point
	requires $A,B\in\F_p^\times$. In the nonsplit case Frobenius
	exchanges the basis vectors, so rationality requires
	$A\in\F_{p^2}^\times$ and $B=A^p$. These conditions are also
	sufficient.
	
	Choose $\alpha,\beta$ satisfying the corresponding conditions.
	This is possible in the split case by choosing any
	$\alpha\in\F_p^\times$ and putting $\beta=\kappa_a/\alpha$. In the
	nonsplit case take $\alpha$ of norm $\kappa_a$ by surjectivity of
	the norm and put $\beta=\alpha^p$. The fibre is therefore nonempty.
	For either choice, $u=A/\alpha$ gives a bijection from the rational
	fibre to $T_Q(\F_p)$, since $B=\beta/u$ and the eigenbasis recovers
	$A,B$ uniquely. One may choose any specified point to have $u=1$.
	Rotation multiplies $u$ by $\lambda$, so its orbits correspond to
	cosets of $\langle\lambda\rangle$ and have length $o(a)$.
	
	\section{The orbit of the primitive fibres}\label{sec:endgame}
	
	We use the endgame of Bourgain, Gamburd and Sarnak
	\cite[Section~3]{BGS} in the quantitative form developed by Jiang
	\cite[Section~3]{Jiang}. We choose a single target torus whose
	order is divisible by four. This choice will ensure that negation
	preserves the set of primitive traces. Put
	\[
	q=p-\chi_p(-1),\qquad J(q)=2^{\omega(q)}\frac{q}{\varphi(q)},
	\qquad B_p=4\sqrt p\,\frac{p+1}{p}J(q),
	\]
	where $\chi_p$ is the quadratic character and $\omega(q)$ counts
	the distinct prime divisors of $q$. Then $4\mid q$. We call
	$\lambda+\lambda^{-1}$ a \emph{primitive trace} if $\lambda$
	generates $T_q(\F_p)$. For $q>4$ such a trace is neither zero nor
	parabolic. A \emph{primitive fibre} is obtained by fixing one
	coordinate at a primitive trace. By \eqref{eq:fibre} each such
	fibre is a single rotation orbit.
	
	Two point counts enter the proof. The first takes a long rotation
	orbit to a primitive fibre. The second finds a primitive fibre
	meeting two prescribed ones. We give both counts for the classical
	surface, computing ramification over $\K$ and counting rational
	points over $\F_p$.
	
	\begin{lem}\label{lem:curve-count}
		Let $p\ge7$, $Q_1,Q_2\in\{p-1,p+1\}$, $i\mid Q_1$ and $j\mid Q_2$.
		Assume $\alpha\beta\notin\{0,1\}$ and
		\[
		\begin{cases}
			\alpha,\beta\in\F_p^\times &\text{if } Q_1=p-1,\\
			\alpha\in\F_{p^2}^\times,\quad\beta=\alpha^p
			&\text{if } Q_1=p+1.
		\end{cases}
		\]
		Let $N$ count the pairs $(u,v)\in T_{Q_1}(\F_p)\times T_{Q_2}(\F_p)$
		such that
		\[
		\alpha u^i+\beta u^{-i}=v^j+v^{-j}.
		\]
		Then
		\begin{equation}\label{eq:weil-count}
			\left|\frac{N}{ij}-\frac{p}{ij}\right|
			\le 4\sqrt p.
		\end{equation}
	\end{lem}
	\begin{proof}
		Both expressions define maps to the affine $y$-line over $\F_p$.
		Indeed, in a multiplicative coordinate on the geometric nonsplit
		torus, Frobenius acts by $u\mapsto u^{-p}$. For the first map
		$f(u)=\alpha u^i+\beta u^{-i}$ in the nonsplit case, the condition
		$\beta=\alpha^p$ gives $f(u^{-p})=f(u)^p$. The same identity holds
		for $v^j+v^{-j}$ on a nonsplit target torus.
		
		Over $K=\K$ the maps extend to covers of the projective $y$-line
		of degrees $2i$ and $2j$. The extensions of function fields $K(u)/K(y)$
		and $K(v)/K(y)$ are both Galois. Indeed, multiplication by the $i$-th
		roots of unity and the map $u\mapsto c/u$, where $c^i=\beta/\alpha$,
		generate $2i$ automorphisms of the first extension. The second has
		the analogous $2j$ automorphisms with $c=1$. Both covers are tame
		since $p\nmid 2ij$.
		Their finite branch sets are
		\[
		\{\pm2\sqrt{\alpha\beta}\},\qquad\{\pm2\},
		\]
		respectively, each with inertia of order two. These sets are
		disjoint by hypothesis.
		
		The intersection of the two function fields over $K(y)$ can therefore ramify only at infinity. A tame cover of degree $r>1$ with this property would have different of degree at most $r-1$, giving $2g-2\le-r-1<-2$ by Riemann--Hurwitz. The intersection is thus $K(y)$. Since both extensions are Galois, they are
		linearly disjoint. The generic fibre of the geometric fibre product therefore has a field of degree $4ij$ over $K(y)$ as its coordinate ring.
		The maps are finite flat, being finite maps between smooth curves.
		Consequently the algebra of the fibre product over any affine open
		of the base injects into that field. This proves geometric
		integrality.
		
		Let $h=\gcd(i,j)$. In the compositum the inertia group at infinity is cyclic and projects onto inertia groups of orders $i$ and $j$. It embeds in their product, so its order is $\operatorname{lcm}(i,j)$.
		Thus there are $4h$ geometric points above infinity on the normalization. Each of the four finite
		branch values contributes $2ij$ to the different. Hence
		\[
		2g-2=-8ij+4(2ij)+(4ij-4h)=4ij-4h,\qquad
		g=2ij-2h+1.
		\]
		Over the affine line the fibre product is smooth, since the two
		maps never ramify over the same finite value. Thus $N$ counts the
		rational points on the smooth projective model except for the
		$b_\infty$ rational points above infinity, where $0\le b_\infty\le4h$.
		Hasse--Weil gives
		\[
		\begin{aligned}
			|N-p|&\le (4ij-4h+2)\sqrt p+|1-b_\infty|\\
			&\le (4ij-4h+2)\sqrt p+4h-1\le 4ij\sqrt p ,
		\end{aligned}
		\]
		using $h\ge1$ and $p\ge7$. Division by $ij$ proves the claim.
	\end{proof}
	
	For prescribed first two coordinates $a,y$, the equation in the
	third coordinate is $z^2-ayz+a^2+y^2=0$. Its discriminant is
	\[
	\Delta_a(y)=(a^2-4)y^2-4a^2.
	\]
	To reach two fibres through the same middle coordinate we must
	make both discriminants squares, allowing zero.
	
	\begin{lem}\label{lem:middle}
		Assume $q>4$ and let $a,c$ be primitive traces. For $j\mid q$
		put $K_j=T_q(\F_p)^j$, the subgroup of index $j$. Let $G_j$ count
		the triples $(s,v,w)\in K_j\times\F_p^2$ satisfying
		\[
		y=s+s^{-1},\qquad v^2=\Delta_a(y),\qquad w^2=\Delta_c(y).
		\]
		When $a^2=c^2$ omit $w$ and its equation, counting only pairs
		$(s,v)$. In either case
		\[
		|G_j-p/j|\le16\sqrt p .
		\]
	\end{lem}
	\begin{proof}
		Write $s=t^j$ with $t\in T_q(\F_p)$. The resulting count is
		$jG_j$, since each $s\in K_j$ has exactly $j$ rational preimages.
		As in Lemma~\ref{lem:curve-count}, the map $t\mapsto t^j+t^{-j}$ is defined over $\F_p$ on this torus.
		
		First suppose $a^2\ne c^2$. Over $\K$ the zeros of $\Delta_a$ and $\Delta_c$ are the pairs $\{\pm2\sqrt{\kappa_a}\}$ and $\{\pm2\sqrt{\kappa_c}\}$. They are disjoint because
		$r\mapsto r/(r-4)$ is injective on its domain, and neither pair meets $\{\pm2\}$.
		Each radicand after substitution therefore has $4j$ simple zeros, with the two sets disjoint. The odd valuations at these zeros show that neither radicand nor their product is a square in $\K(t)$.
		The two square roots thus give a geometrically irreducible cover of degree four. The affine curve above the torus is smooth by the simplicity and disjointness of the zeros.
		
		At $0$ and $\infty$ both pole orders are $2j$. Every unit in the geometric completed local ring is a square by Hensel's lemma, so the cover is unramified there. Each of the $8j$ simple zeros contributes two to the different. Riemann--Hurwitz gives
		$2g-2=-8+16j$, or $g=8j-3$. The projective model has eight
		geometric points over $0,\infty$ in all.
		
		If $a^2=c^2$, the single double cover has $4j$ simple branch points,
		genus $2j-1$ and four geometric points over $0,\infty$. Let
		$b_\infty$ count the rational points among the omitted geometric
		points in either case. By Hasse--Weil,
		\[
		|jG_j-p|\le 2g\sqrt p+|1-b_\infty|
		\le\begin{cases}
			(16j-6)\sqrt p+7 & (a^2\ne c^2),\\
			(4j-2)\sqrt p+3 & (a^2=c^2).
		\end{cases}
		\]
		Since $q>4$ implies $p\ge7$, the two bounds are at most
		$16j\sqrt p$ and $4j\sqrt p$, respectively.
	\end{proof}
	
	\begin{prop}\label{prop:primitive}
		Suppose $q>4$ and $p>16J(q)\sqrt p$. A single $H$-orbit $\C$
		contains all primitive fibres, every point with a parabolic
		coordinate and every point with a coordinate of ordinary order
		greater than $B_p$. Moreover $\C$ is $\V$-invariant.
	\end{prop}
	\begin{proof}
		For $K_j$ as in Lemma~\ref{lem:middle} and $s\in T_q(\F_p)$ we have
		\[
		\mathbf 1_{\ord(s)=q}=\sum_{\substack{j\mid q\\s\in K_j}}\mu(j),
		\qquad
		\sum_{j\mid q}\frac{\mu(j)}{j}=\frac{\varphi(q)}q,\qquad
		\sum_{j\mid q}|\mu(j)|=2^{\omega(q)}.
		\]
		Indeed, for $s$ the $r$-th power of a generator, $s\in K_j$
		is equivalent to $j\mid r$.
		
		For primitive traces $a,c$, the number of configurations in
		Lemma~\ref{lem:middle} with $s$ primitive is therefore
		\[
		\sum_{j\mid q}\mu(j)G_j
		\ge \frac{p\varphi(q)}q-16\sqrt p\,2^{\omega(q)}>0 .
		\]
		This gives a primitive $y=s+s^{-1}$ and points $(a,y,z_1)$,
		$(c,y,z_2)$ on the surface. The two points are joined by rotations
		fixing $y$, and each of the fibres $x=a$ and $x=c$ is itself a
		rotation orbit. Primitive traces exist by cyclicity, and their
		fibres are nonempty by \eqref{eq:fibre}. Permuting coordinates
		now places every primitive fibre in a single $H$-orbit $\C$.
		
		Next take a point with first coordinate $a\ne0,\pm2$ of ordinary
		order $m_0$, and choose \eqref{eq:fibre} with $u=1$ at that point.
		Write $Q$ for the order of the corresponding torus group and
		$i=Q/m_0$. Let $F_j$ count pairs
		$(u,v)\in\langle\lambda\rangle\times K_j$ such that
		$\alpha u+\beta u^{-1}=v+v^{-1}$. On rational points the $i$-th
		power map onto $\langle\lambda\rangle$ and the $j$-th power map
		onto $K_j$ have fibres of sizes $i$ and $j$, respectively. Thus
		Lemma~\ref{lem:curve-count} gives $|F_j-p/(ij)|\le4\sqrt p$.
		The number of pairs with $v$ primitive is at least
		\[
		\frac{p\varphi(q)}{iq}-4\sqrt p\,2^{\omega(q)}.
		\]
		This is positive if $m_0>B_p$, since then
		$p/i=pm_0/Q>4\sqrt p\,J(q)$. The rotation orbit therefore meets
		a primitive fibre. The excluded trace $0$ has order $4<B_p$.
		
		For $a=2$ the equation is $(z-y)^2=-4$. On the line $z-y=\delta$
		with $\delta^2=-4$, rotation translates $y$ by $\delta$. For
		$a=-2$ the equation is $(y+z)^2=-4$, and on $y+z=\delta$ the
		square of the rotation translates $y$ by $-2\delta$. Thus on each
		nonempty rational line $y$ runs through $\F_p$, in particular
		through a primitive trace.
		
		Finally, if $\lambda$ has order $q$, so does
		$-\lambda=\lambda^{q/2+1}$ because $4\mid q$ gives
		$\gcd(q,q/2+1)=1$. Hence $\V$ preserves the set $U$ of points
		with a primitive coordinate. We have $\C=HU$, and $H$ normalizes
		$\V$. For $v\in\V$, $h\in H$ and $P\in U$ it follows that
		\[
		v(hP)=h\bigl((h^{-1}vh)P\bigr)\in HU.
		\]
		Applying the same argument to $v^{-1}$ proves $v\C=\C$.
	\end{proof}
	
	For $p\equiv1\pmod4$ one can also join the primitive fibres
	directly. Choose $\delta\in\F_p$ with $\delta^2=-4$. The line
	$(2,y,y+\delta)$ is a single rotation orbit meeting every
	primitive fibre in the second coordinate. Permutations give the
	other orientations.
	
	\begin{lem}\label{lem:J}
		If $p\ge P_0:=3\cdot10^{67}$, then $J(q)<74q^{1/6}$, the
		hypotheses of Proposition~\ref{prop:primitive} hold and
		$B_p<300p^{2/3}$.
	\end{lem}
	\begin{proof}
		Let $k=\omega(q)$. The $j$-th smallest prime divisor of $q$ is
		at least $2j-1$ for $j\ge2$. The inequality
		\[
		\left(\frac{2j-1}{2j-2}\right)^2<\frac{2j-1}{2j-3}
		\]
		gives $q/\varphi(q)\le2\sqrt{2k-1}$ by telescoping. For $k\le39$
		we obtain $J(q)<18\cdot2^{39}<10^{13}$, while
		$q^{1/6}>(3/2)10^{11}$ since $q\ge P_0-1$.
		
		For $k\ge40$ let $r_j$ be the $j$-th prime and write
		$P_n=\prod_{j=1}^{n}r_j$ for $n\ge1$. Since $4\mid q$, the integer $q$
		is at least twice the product of its distinct prime divisors.
		Each such divisor $\ell$ contributes a factor
		$2\ell^{5/6}/(\ell-1)$ to the resulting bound for $J(q)/q^{1/6}$.
		The function $2x^{5/6}/(x-1)$ decreases on $x>1$ and is less than
		one for $x\ge71$, since $64\cdot71^5<70^6$. We may therefore omit
		all but the first forty prime factors and replace these by the
		smallest possible primes, obtaining
		\[
		\frac{J(q)}{q^{1/6}}\le
		\frac{2^{40}}{(2P_{40})^{1/6}}\prod_{j=1}^{40}\frac{r_j}{r_j-1}.
		\]
		The first ten primes give $P_{10}=6\,469\,693\,230$ and
		$P_{10}/\varphi(P_{10})=P_{10}/1\,021\,870\,080<13/2$. For the
		remaining thirty the telescoping bound gives $\sqrt{79/19}<41/20$.
		To bound $P_{40}$ below, pair the first and last primes in each
		row, then the second and penultimate, and so on.
		\[
		\begin{array}{clr}
			\toprule
			j & r_j &\text{Each pair product exceeds}\\
			\midrule
			11\text{--}20 &31,37,41,43,47,53,59,61,67,71 &2200\\
			21\text{--}30 &73,79,83,89,97,101,103,107,109,113 &8000\\
			31\text{--}40 &127,131,137,139,149,151,157,163,167,173 &21000\\
			\bottomrule
		\end{array}
		\]
		This gives $P_{40}>6\cdot10^9(3.6\cdot10^{11})^5>32\cdot10^{66}$.
		Since $2^{40}<1.1\cdot10^{12}$, we conclude that
		\[
		J(q)/q^{1/6}<(11/2)(13/2)(41/20)=5863/80<74.
		\]
		Finally $q\le p+1$ gives $16J(q)\sqrt p<16\cdot148p^{2/3}<p$
		and $B_p<296(1+1/p)^{7/6}p^{2/3}<300p^{2/3}$.
	\end{proof}
	
	\subsection*{The complement}
	For the rest of Part~I fix $p\ge P_0$ and suppose, towards a
	contradiction, that $\B=X^*(p)\setminus\C$ is nonempty.
	It is $H$-invariant by definition and $\V$-invariant by
	Proposition~\ref{prop:primitive}. Lemma~\ref{lem:div} gives
	$4p\mid|\B|$ and
	\begin{equation}\label{eq:lower}
		|\B/\V|\ge p.
	\end{equation}
	All coordinates in $\B$ are nonparabolic. Let $m$ and $d$ denote
	their maximum ordinary order and maximum semiorder, respectively.
	Then
	\begin{equation}\label{eq:md}
		m=2d,\qquad d>2,\qquad m<300p^{2/3}.
	\end{equation}
	Indeed, every ordinary order is at most twice its semiorder. Take
	a trace of semiorder $d$. Its eigenvalue has order $2d$ or $d$.
	In the latter case $d$ is odd and the negative eigenvalue has
	order $2d$. We can negate the chosen trace by changing its sign
	and that of one other coordinate within $\B$. Thus $m=2d$.
	If $d\le2$, all coordinates would vanish, which is impossible.
	The upper bound follows from $m\le B_p$ and Lemma~\ref{lem:J}.
	
	\section{Tang's rational quotient}\label{sec:quotient}
	
	In this section and the next we work over $k=\K$ for any odd
	prime $p$. We count zeros on the normalization over $k$. The independence
	argument in Lemma~\ref{lem:diamond} also uses a closed point of degree
	$p$ over $k(\zeta^p)$. We follow Tang \cite[Section~9.1]{Tang} for
	the quotient, the four boundary points, the divisors of $X,Y$
	and the birationality of the power map. We spell out the
	relation between the affine models because the two branches of a
	node must be counted separately in Section~\ref{sec:prior}.
	
	Fix $a,b\in k^\times$ with $ab\ne1$ and consider the torus curve
	\[
	au+b/u=v+1/v .
	\]
	Under $(u,v)\mapsto(-u,-v)$ the functions $X=u^2$ and $Y=v^2$
	are invariant. Squaring gives $Y(aX+b)^2=X(Y+1)^2$, or
	\begin{equation}\label{eq:quot}
		a^2X^2Y-XY^2+2(ab-1)XY-X+b^2Y=0 .
	\end{equation}
	The discriminant in $Y$ is
	$(aX+b)^2\bigl((aX+b)^2-4X\bigr)$. The second factor has two distinct nonzero roots, since its discriminant is $16(1-ab)$ and both its leading and constant coefficients are nonzero. Thus
	\eqref{eq:quot} is irreducible over $k(X)$ and, by primitivity
	in $Y$, over $k[X,Y]$.
	
	A further invariant is $\zeta=u/v$. The original equation gives
	$(a\zeta-1)v^2=1-b/\zeta$, whence
	\begin{equation}\label{eq:param}
		X=\frac{\zeta(\zeta-b)}{a\zeta-1},\qquad
		Y=\frac{\zeta-b}{\zeta(a\zeta-1)} .
	\end{equation}
	Conversely $aX+b=\zeta(Y+1)$. The inverse rational function
	$\zeta=(aX+b)/(Y+1)$ therefore identifies the normalization of
	the projective closure with $\mathbb P^1_\zeta$. Its boundary
	consists of the four distinct points $0,b,1/a,\infty$, and
	\begin{align*}
		\operatorname{div}(X)&=[0]+[b]-[1/a]-[\infty],\\
		\operatorname{div}(Y)&=[b]+[\infty]-[0]-[1/a].
	\end{align*}
	
	To describe the quotient on the torus, let
	$A=k[X^{\pm1},Y^{\pm1}]\subset k(\zeta)$ and
	\[
	R=k[\zeta,\zeta^{-1},(\zeta-b)^{-1},(a\zeta-1)^{-1}].
	\]
	We have $R=A[\zeta]$ since
	\[
	\zeta^2=X/Y,\quad \zeta^{-1}=Y\zeta/X,\quad
	(a\zeta-1)^{-1}=\frac{a\zeta Y-1}{1-ab},\quad
	\zeta-b=\zeta Y(a\zeta-1).
	\]
	In particular $R$ is integral over $A$. As a localization of $k[\zeta]$ with fraction field $k(X,Y)$ it is integrally closed, hence is the normalization of $A$. The coordinate ring of the original torus curve is $R[v]/(v^2-Y)$, with $u=\zeta v$.
	Indeed, the identities above hold in its coordinate ring and supply all the inverses in $R$. Conversely the formulas for $u,v$ recover the equation and both are units. In the $R$-basis $1,v$, simultaneous negation fixes the first vector and negates the second. The invariant ring is exactly $R$.
	
	The inverse formula for $\zeta$ fails at $(-b/a,-1)$. Translating by $h=X+b/a$, $l=Y+1$ gives the tangent cone
	$-a^2h^2+(b/a)l^2=0$, a pair of distinct lines. The two points of the normalization above this node are $\zeta=\pm\sqrt{b/a}$.
	Indeed $\zeta^2=X/Y$ forces these values and \eqref{eq:param}
	gives both, away from the boundary.
	
	\begin{lem}\label{lem:power}
		For integers $t,e\ge1$ with $p\nmid te$, put $U=X^t$, $W=Y^e$
		and $L=k(\zeta)$. Then $k(U,W)=L$. An irreducible equation of
		the image in $(U,W)$ has bidegree $(2e,2t)$.
	\end{lem}
	\begin{proof}
		Since $L=k(X,Y)$ and $X,Y$ satisfy separable power equations, $L/k(U,W)$ is separable. Any embedding over $k(U,W)$ into an algebraic closure of $L$ sends $(X,Y)$ to $(\eta X,\xi Y)$ for roots of unity $\eta,\xi$. Write $P$ for the left side of \eqref{eq:quot}. Then $P(\eta X,\xi Y)$ vanishes in $L$. By irreducibility and primitivity, $P$ generates the ideal of polynomial relations between $X$ and $Y$. Equality of bidegrees therefore gives the polynomial identity $P(\eta X,\xi Y)=cP(X,Y)$ for some $c\in k^\times$.
		The linear terms give $\eta=\xi=c$, and the nonzero $XY$ term gives $\eta\xi=c$. Thus $\eta=\xi=1$. The identity is the only embedding, proving equality of the fields.
		
		The pole divisors of $U,W$ have degrees $2t,2e$, respectively.
		Consequently the image equation has degree $[L:k(U)]=2t$ in $W$
		and degree $[L:k(W)]=2e$ in $U$.
	\end{proof}
	
	\section{A Wronskian on a diamond of Laurent monomials}\label{sec:wronskian}
	
	Retain $k,L,U,W$ and $p\nmid te$ from Lemma~\ref{lem:power}.
	Let $\alpha_1,\ldots,\alpha_{H_0}\in k^\times$ be distinct,
	where $H_0\ge1$. Put $F(T)=\prod_{i=1}^{H_0}(T-\alpha_i)$
	and let $G$ be the degree of the common zero divisor of
	$F(U)$ and $1-W$ off the four boundary points. Thus a common
	zero $P$ contributes
	$\min\{\ord_P F(U),\ord_P(1-W)\}$. The degrees give
	\[
	G\le\min(2H_0t,2e).
	\]
	
	Tang \cite[Lemma~9.1]{Tang} bounds $G$ by a Wronskian on this
	quotient. We choose a space of Laurent polynomials by using the
	four boundary valuations of $U^iW^j$, namely
	\[
	\pm(ti+ej),\qquad \pm(ti-ej).
	\]
	Since $\max\{|ti+ej|,|ti-ej|\}=t|i|+e|j|$, a diamond controls
	both widths at once. Translating it preserves the widths and lets
	us choose enough lattice points.
	
	\begin{lem}\label{lem:diamond}
		Suppose $R>0$ and $N\ge1$ is an integer satisfying
		\[
		N+H_0\le\frac{2R^2}{te},\qquad R<te,\qquad 4R\le p.
		\]
		Then
		\[
		G\le\frac{4H_0R}{N}+N-1.
		\]
	\end{lem}
	\begin{proof}
		Let $\mathcal D=\{(i,j)\in\mathbb R^2:t|i|+e|j|\le R\}$.
		The average number of lattice points in $\mathcal D+s$ for
		$s\in[0,1)^2$ is the area $2R^2/(te)$, by integrating the sum
		of the translated indicator functions over $\mathbb Z^2$. Choose $N+H_0$ lattice points in a translate attaining at least this average. Translate them all by the negative of one of them to obtain a set $\Omega$ containing $(0,0)$ and still lying in a translate of $\mathcal D$.
		
		\smallskip\noindent
		\emph{Independence over the field of $p$-th powers.}
		Set $E=L^p=k(\zeta^p)$. Suppose the monomials indexed by $\Omega$
		are dependent over $E$. With $Z$ an indeterminate over $E$, form
		\[
		h(Z)=\sum_{(i,j)\in\Omega}c_{ij}U(Z)^iW(Z)^j\in E(Z),
		\qquad h(\zeta)=0,
		\]
		where the $c_{ij}\in E$ are not all zero and $U(Z),W(Z)$ denote
		the same rational functions in the fresh variable $Z$.
		
		First, $h(Z)$ is nonzero. After subtracting the minimum exponent
		in each variable, the formal Laurent polynomial becomes a nonzero
		polynomial of degree at most $2R/e<2t$ in its second variable.
		The relation in Lemma~\ref{lem:power} still generates the ideal
		of relations over $E$. Indeed, clear denominators in $\zeta^p$ and compare coefficients of its powers, using the algebraic independence of $Z$ and $\zeta^p$ over $k$. Each coefficient relation over $k$ is a multiple of that equation. Thus the degree in the second variable is too small for a relation.
		
		All possible poles of $h$ on $\mathbb P^1_E$ are at the four $E$-rational boundary points. At each such point the maximum of the negatives of the monomial valuations bounds the pole order and is nonnegative because $(0,0)\in\Omega$. The sum of these four maxima is the sum of the widths of $ti+ej$ and $ti-ej$ on $\Omega$. Each width is integral and at most $2R$. Hence
		\[
		\deg(h)_\infty\le2\lfloor2R\rfloor<p,
		\]
		where strictness also holds when $4R=p$, since $p$ is odd.
		But $[L:E]=p$, so $Z^p-\zeta^p$ is the minimal polynomial of
		$\zeta$ over $E$. Its closed point on $\mathbb P^1_E$ lies away
		from the boundary. The equality $h(\zeta)=0$ forces a zero
		divisor of degree at least $p$, contradicting equality of the
		degrees of the zero and pole divisors. This proves independence.
		
		\smallskip\noindent
		\emph{The Wronskian.}
		In the $k$-span of the formal Laurent monomials impose vanishing
		at each $(\alpha_i,1)$. These $H_0$ linear conditions leave a
		space of dimension at least $N$. Choose $N$ independent members
		and evaluate them at $(U,W)$ to obtain $f_1,\ldots,f_N$. Their
		coefficient matrix has rank $N$ over $k$ and hence over $E$.
		The monomial independence just proved gives independence of the
		$f_j$ over $E$.
		
		The constants of $D=d/d\zeta$ in $L$ are exactly $E$, as is
		seen by expanding in the $E$-basis $1,\zeta,\ldots,\zeta^{p-1}$.
		In particular $N\le p$, and the ordinary Wronskian
		$\operatorname{Wr}_{\zeta}(f_1,\ldots,f_N)=
		\det(D^i f_j)_{0\le i<N,\,1\le j\le N}$ is nonzero.
		For completeness, write $f_j=f_1g_j$. The triangular form of
		the Leibniz rule gives
		\[
		\operatorname{Wr}_{\zeta}(f_1,\ldots,f_N)
		=f_1^N\operatorname{Wr}_{\zeta}(1,g_2,\ldots,g_N).
		\]
		Expanding along the first column leaves the Wronskian of $Dg_2,\ldots,Dg_N$. Any $E$-linear relation among these derivatives would put the corresponding combination of $g_2,\ldots,g_N$ in $E$, contrary to independence of $1,g_2,\ldots,g_N$. Induction from $N=1$ proves nonvanishing.
		
		Put $\Sigma=N(N-1)/2$. For local parameters $x,y$, the $i$-th
		derivative in $x$ has leading term $(dy/dx)^i(d/dy)^i$ followed
		by lower derivatives. Thus
		\[
		\mathcal W=\operatorname{Wr}_x(f_1,\ldots,f_N)
		(dx)^{\otimes\Sigma}
		\]
		is a nonzero meromorphic section of the $\Sigma$-th tensor power
		of the canonical bundle on $\mathbb P^1_k$. Its divisor has
		degree $-2\Sigma$.
		
		\smallskip\noindent
		\emph{Local contributions.}
		All the $f_j$ are regular off the boundary. If $P$ contributes
		$m$ to $G$, there is a unique $i$ with $U(P)=\alpha_i$.
		Each Laurent polynomial in $S,T$ chosen to define an $f_j$ lies
		in the ideal $(S-\alpha_i,T-1)$. As the
		$\alpha_i$ are distinct, both $U-\alpha_i$ and $W-1$ vanish to
		order at least $m$ at $P$. The same holds for every $f_j$.
		Factoring out a common local factor of order $m$ multiplies the
		Wronskian of the remaining regular functions by its $N$-th power.
		The total contribution off the boundary is therefore at least $NG$.
		
		At a boundary point $P$ write $v_P(i,j)=\ord_P(U^iW^j)$.
		Cauchy--Binet expands the Wronskian in minors using $N$ of the
		$N+H_0$ monomial columns. A derivative of order $r$ in a local
		parameter lowers any valuation by at most $r$. Omitting $H_0$
		columns therefore gives the lower bound
		\[
		\ord_P\mathcal W\ge
		\sum_{(i,j)\in\Omega}v_P(i,j)
		-H_0\max_{(i,j)\in\Omega}v_P(i,j)-\Sigma.
		\]
		Summed over the boundary, the first terms cancel, since the four
		valuations of each monomial sum to zero. The four maxima sum to
		at most $4R$ by the same two width bounds used above. Consequently
		\[
		-2\Sigma\ge NG-4H_0R-4\Sigma,
		\]
		which proves the lemma.
	\end{proof}

	Taking $R^2=(N+H_0)te/2$ leaves a single integer parameter $N$. We first choose it for the cube-root bound. A second choice will give a bound for one orbit even when the characteristic restricts the radius.
	
	\begin{lem}\label{lem:diamond-opt}
		Put
		\[
		B=(2H_0^2te)^{1/3},\qquad
		c_t^\star=\frac{1+2\sqrt{1+\min\{2/9,1/\sqrt{3t}\}}}{3}.
		\]
		If $44H_0t^2e^2\le p^3$, then
		\[
		G\le 3B+H_0-\tfrac17,\qquad G\le3c_t^\star B.
		\]
	\end{lem}
	\begin{proof}
		Write $T=te$. The degree bound suffices if
		$3B\ge\min(2H_0t,2e)$. Otherwise multiplying $3B<2H_0t$ by
		$3B<2e$ gives $9B^2<4H_0T=2B^3/H_0$, so $B/H_0>9/2$.
		Cubing $3B<2e$ gives $e^2>(27/4)H_0^2t$, hence
		$B/H_0>\sqrt{3t}$.
		
		Take $N=\lfloor B\rfloor$ and $R=\sqrt{(N+H_0)T/2}$.
		Then $N\ge1$ and $N+H_0\le B+H_0<(11/9)B<2T$, the last
		inequality following from $2T/B=(B/H_0)^2$. Thus $R<T$. Also
		\[
		(4R)^3
		=32\left(\frac{N+H_0}{B}\right)^{3/2}H_0T^2
		<32(11/9)^{3/2}H_0T^2<44H_0T^2\le p^3 .
		\]
		Lemma~\ref{lem:diamond} gives
		\[
		G\le\frac{2B^{3/2}\sqrt{N+H_0}}{N}+N-1.
		\]
		To bound the cost of rounding, put
		$\delta=B-N$, $x=\delta/B$, $y=H_0/B$. Then $0\le\delta<1$ and
		$0\le x<y<2/9$. Concavity of the square root gives
		\[
		2\left(\frac{\sqrt{1+y-x}}{1-x}-\sqrt{1+y}\right)
		\le\frac{x(1+2y)}{(1-x)\sqrt{1+y}}\le\frac{13}{7}x .
		\]
		Substitution yields
		\[
		G\le B+2B\sqrt{1+y}-1+\tfrac67\delta
		< B+2B\sqrt{1+y}-\tfrac17 .
		\]
		Now $\sqrt{1+y}\le1+y/2$ gives the first estimate and
		$y<\min\{2/9,1/\sqrt{3t}\}$ gives the second.
	\end{proof}
	
	\begin{lem}\label{lem:diamond-linear}
		If $H_0=1$, $1\le t<p/100$ and $p\nmid te$, then
		\[
		G\le\max\{3(2te)^{1/3},(73/6)te/p\}.
		\]
	\end{lem}
	\begin{proof}
		Set $T=te$, $B=(2T)^{1/3}$ and $M=p^2/(8T)$. With
		$R=\sqrt{(N+1)T/2}$ the condition $4R\le p$ is exactly $N+1\le M$. The degree bound suffices if $3B\ge\min(2t,2e)$ or if $e\ge p/6$,
		since in the latter case $G\le2t\le12T/p$. In the remaining case $B>9/2$ as above, and $t<p/100$, $e<p/6$ give $M>75$. Take
		\[
		N=\min\{\lceil B\rceil,\lfloor M\rfloor-1\}.
		\]
		Then $N\ge1$, $N+1\le M$ and $N+1\le\lceil B\rceil+1<B+2<2T$.
		Thus $R<T$ and Lemma~\ref{lem:diamond} yields
		\[
		G\le\frac{2B^{3/2}\sqrt{N+1}}{N}+N-1.
		\]
		
		If $N=\lceil B\rceil$, put $\delta=N-B\in[0,1)$.
		By concavity of the square root,
		\[
		2B^{3/2}\sqrt{N+1}
		\le2B^2+B(1+\delta)
		\le N(2B+1-\delta),
		\]
		where the last difference is $\delta(1-\delta)\ge0$. This gives
		$G\le3B$.
		
		Otherwise $N=\lfloor M\rfloor-1<B$, $N>73$ and $M<N+2$.
		Dividing the estimate for $G$ by $T/p$ gives
		\[
		\frac G{T/p}\le
		\frac{8\sqrt{M(N+1)}}{N}+
		\frac{4(N-1)\sqrt M}{B^{3/2}}
		<8+\frac{12}{N}+4<\frac{73}{6}.
		\]
		Here the first term uses $\sqrt{(N+2)(N+1)}\le N+3/2$ and the
		second uses $(N-1)^2(N+2)=N^3-3N+2<N^3<B^3$.
	\end{proof}
	
	\section{Fractional divisor covers and their moments}\label{sec:weights}
	
	If $Y$ has order $r$, then $1-Y^e$ vanishes precisely when
	$r\mid e$. We use Jiang's fractional cover \cite[Lemma~5.1]{Jiang}
	to distribute the required weight among the multiples of $r$. The two terms in Lemma~\ref{lem:diamond-linear} then lead
	to the moments of orders $1/3$ and $1$. We estimate both moments
	for the coprime half-moduli $n_-$ and $n_+$.
	Write $L=n_+=(p+1)/2$. In sums over the half-moduli, $\sum_n$
	runs over $n_-,n_+$ and $\sum_{n,e}$ means $\sum_n\sum_{e\mid n}$.
	
	\begin{defn}
		Let $n$ be a positive integer and $M>0$. A \emph{fractional cover
			up to $M$} for $n$ is a family of nonnegative real weights
		$(w_{n,e})_{e\mid n}$ such that
		\[
		\sum_{t\mid e\mid n}w_{n,e}\geq1
		\qquad(t\mid n,\ t\leq M).
		\]
		The bound $M$ restricts the divisors $t$ to be covered. Divisors $e>M$ may carry weight.
	\end{defn}
	
	\begin{lem}[Jiang]\label{lem:weights}
		For $M\ge1$ and $\rho>0$ the weights
		\[
		w_{n,e}=(M/e)^\rho\prod_{\ell\mid n/e}(1-\ell^{-\rho})
		\qquad(e\mid n)
		\]
		form a fractional cover up to $M$. In products, $\ell$ ranges
		over primes and $\ell^a\parallel n$ runs over the exact prime powers
		in $n$, with $a\geq1$. For every $t\mid n$ and $\gamma>0$ we have
		\begin{align}
			\sum_{t\mid e\mid n}w_{n,e}
			&=(M/t)^\rho,\label{eq:cover}\\
			\sum_{e\mid n}w_{n,e}e^\gamma
			&=M^\rho\prod_{\ell^a\parallel n}
			\left(1+(1-\ell^{-\gamma})
			\sum_{j=1}^a\ell^{(\gamma-\rho)j}\right).\label{eq:moment}
		\end{align}
	\end{lem}
	
	\begin{proof}
		Prescribing the sums in \eqref{eq:cover} and applying M\"obius
		inversion gives
		\[
		\sum_{e\mid k\mid n}\mu(k/e)(M/k)^\rho
		=(M/e)^\rho\sum_{j\mid n/e}\mu(j)j^{-\rho}=w_{n,e}.
		\]
		Each weight is positive, and $(M/t)^\rho\geq1$ for $t\leq M$.
		Interchanging the sums over $e$ and $k$ in the moment gives
		\[
		\sum_{k\mid n}(M/k)^\rho\sum_{e\mid k}\mu(k/e)e^\gamma
		= M^\rho\sum_{k\mid n} k^{\gamma-\rho}
		\prod_{\ell\mid k}(1-\ell^{-\gamma}).
		\]
		Factoring this divisor sum gives \eqref{eq:moment}.
	\end{proof}
	
	We take $\rho=1/3+s$ with $s>0$ and denote the product in
	\eqref{eq:moment} by
	\[
	G_{s,\gamma}(n)=
	\prod_{\ell^a\parallel n}
	\left(1+(1-\ell^{-\gamma})\sum_{j=1}^a
	\ell^{(\gamma-1/3-s)j}\right).
	\]
	
	\subsection*{The cube-root moment}
	For $s,\tau,\gamma>0$ put
	\[
	c_\ell(s,\tau,\gamma)=
	\max_{a\in\mathbb Z_{\geq0}}\ell^{-\tau a}
	\left(1+(1-\ell^{-\gamma})\sum_{j=1}^a\ell^{-sj}\right).
	\]
	The expression being maximized starts at one and tends to zero.
	The ratio of consecutive terms is at most
	$\ell^{-\tau}(1+\ell^{-s})$, so $c_\ell=1$ for
	$\ell>2^{1/\tau}$. Thus only finitely many factors in
	$\prod_\ell c_\ell$ differ from one.
	
	For $\gamma=1/3$, put
	$D_\pm=\prod_{\ell\mid n_\pm}c_\ell(s,\tau,1/3)$.
	Then $G_{s,1/3}(n_\pm)\leq L^\tau D_\pm$. Since $D_\pm\geq1$
	and the two prime supports are disjoint,
	\[
	D_-+D_+\leq 1+D_-D_+\leq1+\prod_\ell c_\ell(s,\tau,1/3).
	\]
	Taking $s=1/170$ and $\tau=14/125$ and using the product estimate
	in Appendix~\ref{app:cert}, we obtain
	\begin{equation}\label{eq:cube}
		\sum_nG_{1/170,1/3}(n)
		\leq L^{14/125}\left(1+\prod_\ell c_\ell(1/170,14/125,1/3)\right)
		<48L^{14/125}.
	\end{equation}
	
	\subsection*{The linear moment}
	Let $0<s\leq1/24$ and $r=2/3-s$, so $5/8\leq r<2/3$.
	For each prime power the geometric sum gives
	\[
	1+(1-\ell^{-1})\sum_{j=1}^a\ell^{rj}
	=\ell^{ra}\frac{1-\ell^{-1}}{1-\ell^{-r}}
	+\frac{\ell^{-1}-\ell^{-r}}{1-\ell^{-r}}
	\leq \ell^{ra}\frac{1-\ell^{-1}}{1-\ell^{-r}}.
	\]
	The logarithm of the last fraction has second derivative
	$(\log\ell)^2\ell^{-r}/(1-\ell^{-r})^2$ in $r$. Its values at
	$1/2$ and $1$ are $\log(1+\ell^{-1/2})$ and $0$, respectively.
	Bounding it by the chord between these endpoints gives
	\[
	G_{s,1}(n)\leq n^r
	\left(\prod_{\ell\mid n}(1+\ell^{-1/2})\right)^{2(1-r)}.
	\]
	
	The factor $(1+\ell^{-1/2})\ell^{-1/12}$ decreases with $\ell$.
	It exceeds one at $13$ and is less than one at $17$, since
	$13<(5/4)^{12}<17$ and $13<4^2<17$. Thus only the first six
	primes can increase the normalized product. For these primes the respective upper bounds for $1+\ell^{-1/2}$ are
	\[
	1.708,\quad 1.578,\quad 1.448,\quad 1.379,\quad 1.302,\quad 1.278,
	\]
	as one checks by subtracting one and squaring. Pairing successive
	entries gives products below $27/10$, $2$ and $5/3$. Since
	$30030^{1/12}>7/3$, it follows that
	\[
	\frac{\prod_{\ell\mid n}(1+\ell^{-1/2})}{n^{1/12}}
	\leq\prod_{\ell\leq13}\bigl((1+\ell^{-1/2})\ell^{-1/12}\bigr)
	<\frac{(27/10)\cdot2\cdot(5/3)}{7/3}=\frac{27}{7}.
	\]
	Using $2(1-r)\leq3/4$ yields
	\begin{equation}\label{eq:linearmoment}
		G_{s,1}(n)<(27/7)^{3/4}n^{r+1/16}<3n^{35/48-s}.
	\end{equation}
	
	\section{Counting incidences and bounding the maximum semiorder}\label{sec:prior}
	
	Recall from Section~\ref{sec:endgame} that we are assuming
	$\B\ne\varnothing$. A \emph{sign class} is an element of $\B/\V$.
	The squared coordinates and the three semiorders are constant on
	each sign class. We now express the common-zero degree $G$ of
	Section~\ref{sec:wronskian} as an incidence count. We write $G_e$
	to indicate the target exponent $e$, a divisor of either half-modulus.
	
	\begin{lem}\label{lem:incidence}
		Let $x\ne0$ occur as a first coordinate in $\B$, and put $t=t(x)$.
		Choose $H_0\geq1$ distinct orbits of $\rho_x$ on the sign classes
		whose first coordinate has square $x^2$. Their squared parameters $X=u^2$
		form a set $D$ of size $H_0t$. There are distinct nonzero constants
		$\alpha_1,\ldots,\alpha_{H_0}$ such that, for
		$F(T)=\prod_i(T-\alpha_i)$, the common-zero degree of $F(X^t)$
		and $1-Y^e$ is
		\[
		G_e=2\sum_{X_0\in D}\mathbf 1_{r(X_0)\mid e},
		\]
		where $r(X_0)$ denotes the semiorder of the second coordinate
		of the class with parameter $X_0$.
	\end{lem}
	
	\begin{proof}
		Fix the sign of the first coordinate by requiring it to equal $x$.
		Each class then has two representatives, related by
		$(y,z)\mapsto(-y,-z)$. Fix the coefficients $(\alpha,\beta)=(a,b)$
		in \eqref{eq:fibre} for the whole fibre, so $ab=\kappa_x$.
		The remaining sign change acts by $u\mapsto-u$ on the rational
		points of the parameter torus. Thus $X=u^2$ determines the class
		and is determined by it.
		Writing $x=\lambda+\lambda^{-1}$, rotation sends $X$ to
		$\lambda^2X$. If $\ord(\lambda)$ is even, the half-turn on an
		ordinary orbit sends $u$ to $-u$. If it is odd, negation pairs
		two distinct ordinary orbits. In either case the quotient orbit
		has length $t=\ord(\lambda^2)$.
		
		Choose one parameter $X_i$ in each orbit and put $\alpha_i=X_i^t$.
		The orbit through $X_i$ consists of all roots of $X^t=\alpha_i$. Indeed, the $t$ values $X_i\lambda^{2j}$, $0\leq j<t$, are distinct and $p\nmid t$. Disjoint orbits give distinct constants, and hence
		\[
		F(X^t)=\prod_{X_0\in D}(X-X_0).
		\]
		
		Take $X_0=u^2\in D$ and put $y=au+b/u$. No coordinate in $\B$ is parabolic. Thus $v+v^{-1}=y$ has distinct roots $v,v^{-1}$ over $\K$. On the normalization in \eqref{eq:param} we have
		\[
		X(\zeta)-X_0
		=\frac{(\zeta-u/v)(\zeta-uv)}{a\zeta-1}.
		\]
		The numerator does not vanish at $1/a$ since $ab\ne1$.
		Its two roots are simple and exhaust the points over $X_0$.
		Both lie off the boundary since $X_0$ is finite and nonzero. Replacing $(u,v)$ by $(-u,-v)$ leaves both parameters unchanged.
		In particular, when $y=0$ the two points lie over the same affine node $(-b/a,-1)$ but have distinct parameters $u/v$ and $uv$, so both contribute if $e$ is even.
		
		At the two points $Y$ takes the values $v^2$ and $v^{-2}$.
		Both have order $r(X_0)$. Thus $1-Y^e$ vanishes at both points precisely when $r(X_0)\mid e$. Each common zero contributes one
		because $F(X^t)$ has a simple zero there, and different $X_0$
		give disjoint pairs of points.
	\end{proof}
	
	Every $r(X_0)$ lies between $2$ and $d$ and divides exactly one of the coprime half-moduli. For any pair of fractional covers up to $d$, the incidence identity consequently gives
	\[
	\sum_{n,e}w_{n,e}G_e
	=2\sum_{X_0\in D}\sum_n\sum_{r(X_0)\mid e\mid n}w_{n,e}
	\geq 2H_0t.
	\]
	
	\begin{prop}\label{prop:prior}
		If $\B$ is nonempty, then
		$p^{1/4}<d<10^7p^{7140/20875}<10^7p^{7/20}$.
	\end{prop}
	
	\begin{proof}
		By \eqref{eq:md}, $2<d<150p^{2/3}<p/100$. Choose a point in $\B$ with a coordinate of semiorder $d$. After a permutation we may assume that this is the first coordinate.
		Take its orbit in $\B/\V$ under $\rho_x$ and apply Lemma~\ref{lem:weights}
		with $M=d$, $s=1/170$ and $\rho=1/3+s$. Bounding the maximum in Lemma~\ref{lem:diamond-linear} by the sum of its two terms and using \eqref{eq:moment} gives
		\[
		2d\leq 3\sqrt[3]{2}\,d^{2/3+s}\sum_n G_{s,1/3}(n)
		+\frac{73}{6p}d^{4/3+s}\sum_n G_{s,1}(n).
		\]
		This estimate includes all divisors $e$ of both half-moduli.
		
		After division by $2d$, the contribution of the linear term is, by \eqref{eq:linearmoment}, less than
		\[
		\frac{73}{2p}d^{1/3+s}L^{35/48-s}
		<\frac{73}{2}150^{173/510}p^{-7/144-1/510}<\frac15.
		\]
		Indeed $173/510<2/5$ and $150^2<10^5$, whereas
		$7/144+1/510>1/20$ and $p^{1/20}>10^{10/3}>2000$.
		The cube-root term must therefore account for more than $4/5$. By \eqref{eq:cube} and $L<p$ this gives
		\[
		d^{167/510}<90\sqrt[3]{2}\,p^{14/125}<120p^{14/125}.
		\]
		Since $120^4<10^9$, we have
		$120^{510}<10^{1152}<10^{7\cdot167}$. Raising the last bound
		for $d^{167/510}$ to the power $510/167$ proves the upper
		estimate.
		
		For the lower estimate, each squared coordinate takes at most
		\[
		1+\tfrac12\sum_{j=3}^d\varphi(j)<1+d^2/4
		\]
		values, including zero, by Section~\ref{sec:group} and
		$\varphi(j)\leq j-1$. Given two nonzero squared coordinates, we may fix both signs using $\V$. The Markoff quadratic then gives at most two choices for the third coordinate. If one of the first two coordinates vanishes, the other determines the square of the third and the signs of both nonzero coordinates can be chosen independently. The origin is excluded. Thus
		\eqref{eq:lower} yields
		\[
		p\leq|\B/\V|\leq2(1+d^2/4)^2<d^4\qquad(d\geq3).\qedhere
		\]
	\end{proof}
	
	\section{A symmetric bound for the number of sign classes}\label{sec:mass}
	
	A cover may assign more weight to small semiorders than the unit weight required in the definition. We retain this extra weight when we exchange the first two coordinates.
	
	Let $w_{n,e}\geq0$ be weights on the divisors of the two
	half-moduli, and let $v\colon\{2,\ldots,d\}\to[1,\infty)$ be nonincreasing. Suppose that
	\[
	\sum_{t\mid e\mid n}w_{n,e}\geq v(t)
	\qquad(t\mid n,\ 2\leq t\leq d).
	\]
	Put
	\[
	S=\sum_{n,e}w_{n,e}e^{1/3},\qquad A=S/d^{1/3},
	\qquad C=\frac{3\sqrt[3]{2}}{2},\qquad K=C^3=\frac{27}{4}.
	\]
	Throughout this section assume $S^3<10^{14}p^{71/100}$.
	In Section~\ref{sec:osc} we verify this hypothesis for the weights used there. The only bound on $d$ needed for that verification is the preliminary upper bound in Proposition~\ref{prop:prior}.
	
	\subsection*{From one orbit to an entire fibre}
	For a single orbit in a fibre of semiorder $d$, Proposition~\ref{prop:prior} and $e\leq L<p$ give
	\[
	44d^2e^2<44\cdot10^{14}p^{27/10}<p^3.
	\]
	Since $(73/6)^3<54\cdot44$, this implies
	$(73/6)de/p<3(2de)^{1/3}$. Thus the cube-root bound in
	Lemma~\ref{lem:diamond-linear} applies to every divisor $e$.
	Lemma~\ref{lem:incidence} and the coverage condition give
	$2d\leq3(2d)^{1/3}S$, or equivalently
	\begin{equation}\label{eq:new-d}
		d^2\leq KS^3,\qquad d\leq KA^3.
	\end{equation}
	
	Now fix a nonzero value of $x^2$ occurring in $\B$ and put
	$t=t(x)$. Lemma~\ref{lem:diamond-opt} restricts the number of orbits
	we can treat at once. We first choose a number of orbits for which the lemma applies, then show that the fibre contains fewer than this number. Set
	\[
	H_*=\left\lfloor K(c_t^\star)^3 S^3/t^2\right\rfloor+1,
	\]
	with $c_t^\star$ as in that lemma. Since
	$c_t^\star\leq(3+2\sqrt{11})/9<11/10$, we have
	$K(c_t^\star)^3<9$. By \eqref{eq:new-d},
	\[
	H_*t^2\leq9S^3+d^2<16S^3.
	\]
	Hence for every $e\mid n_\pm$, including $e>d$,
	\[
	44H_*t^2e^2<704\cdot10^{14}p^{271/100}<p^3,
	\]
	where $704\cdot10^{14}<10^{17}<p^{29/100}$. This calculation uses no information about the number of orbits in the fibre.
	
	For any choice of $1\leq H_0\leq H_*$ orbits in the fibre,
	let $D$ be the set in Lemma~\ref{lem:incidence} and $f=H_0t$.
	Applying Lemma~\ref{lem:diamond-opt} now gives
	\begin{equation}\label{eq:symmetric-row}
		\sum_{X_0\in D}v(r(X_0))
		\leq \frac12\sum_{n,e}w_{n,e}G_e
		\leq CS c_t^\star f^{2/3}t^{-1/3}.
	\end{equation}
	Indeed $(H_0^2t)^{1/3}=f^{2/3}t^{-1/3}$.
	If the fibre contained at least $H_*$ orbits, we could choose exactly $H_*$. The left side would then be at least $f=H_*t$.
	Cubing after division by $f^{2/3}$ would give
	$H_*t^2\leq K(c_t^\star)^3S^3$, contrary to the choice of $H_*$. We may therefore take all the orbits in this fibre of $\B/\V$	in \eqref{eq:symmetric-row}.
	
	\subsection*{Exchanging the coordinates}
	Index the nonzero values of $x^2$ occurring in $\B$ by $i$.
	Let $f_i$ be the number of sign classes in the corresponding fibre and $t_i$ the common value of $t(x)$ there. For a class $Q$ write $t_x(Q),t_y(Q)$ for the first two semiorders, and use $x(Q)=0$ to mean that its first coordinate vanishes. Interchanging $x$ and $y$ permutes $\B/\V$, so the sums of $v(t_x(Q))$ and $v(t_y(Q))$ over all classes agree. Removing the classes with $x(Q)=0$ gives
	\[
	\sum_{\substack{Q\in\B/\V\\x(Q)\ne0}}v(t_y(Q))-\sum_i f_i v(t_i)
	=\sum_{\substack{Q\in\B/\V\\x(Q)=0}}
	\bigl(v(2)-v(t_y(Q))\bigr)\geq0,
	\]
	since $t(0)=2$ and $v$ is nonincreasing. Summing
	\eqref{eq:symmetric-row} over the nonzero fibres therefore yields
	\[
	\sum_i f_i v(t_i)\leq CS\sum_i c_{t_i}^\star t_i^{-1/3}f_i^{2/3}.
	\]
	
	Fix $\lambda>1$. Multiply this inequality by $\lambda$ and
	subtract $\sum_i(\lambda v(t_i)-1)f_i$ from both sides. Then
	\[
	\sum_i f_i\leq\sum_i\bigl(a_i f_i^{2/3}-b_i f_i\bigr),
	\]
	where $a_i=\lambda CS c_{t_i}^\star t_i^{-1/3}$ and
	$b_i=\lambda v(t_i)-1>0$.
	For $a,b>0$ the maximum of $ay^{2/3}-by$ on $y\geq0$ occurs
	at $y=(2a/(3b))^3$ and equals $4a^3/(27b^2)$. Put
	\[
	h_\lambda(y)=\frac{4\lambda^3}{27(\lambda y-1)^2}
	\qquad(y\geq1).
	\]
	Each summand is at most
	$KS^3(c_{t_i}^\star)^3h_\lambda(v(t_i))/t_i$.
	There are at most $\varphi(t)/2$ squared traces of semiorder $t>2$, and each such semiorder divides just one half-modulus. Consequently
	\[
	\sum_i f_i\leq\frac K2 S^3\sum_n
	\sum_{\substack{t\mid n\\3\leq t\leq d}}
	\frac{\varphi(t)}t (c_t^\star)^3h_\lambda(v(t)).
	\]
	
	It remains to count the classes with $x=0$. Here $y,z\ne0$
	and $z^2=-y^2$. All four choices of signs for $y,z$ are equivalent
	under $\V$, so $y^2$ determines the class. The number of these
	classes is at most $\frac12\sum_{j=3}^d\varphi(j)<d^2/4\leq KS^3/4$
	by \eqref{eq:new-d}. Adding this contribution and applying
	\eqref{eq:lower} gives
	\begin{equation}\label{eq:new-mass}
		p\leq\frac K2 S^3\mathcal R,\qquad
		\mathcal R=
		\sum_n\sum_{\substack{t\mid n\\3\leq t\leq d}}
		\frac{\varphi(t)}t (c_t^\star)^3 h_\lambda(v(t))
		+\frac12.
	\end{equation}
	The final $1/2$ in $\mathcal R$ accounts for the entire fibre $x=0$, to which we have applied no Wronskian estimate.
	
	\section{An oscillatory fractional cover}\label{sec:osc}
	
	In \eqref{eq:new-mass} a larger value of $v(t)$ reduces the contribution of semiorder $t$, at the cost of a possible increase in $S$. We multiply the power $(d/t)^\rho$ in Lemma~\ref{lem:weights} by a normalized factor involving a cosine in $\log(d/t)$. A multiplicative choice of amplitude ensures that M\"obius inversion preserves positivity and that both terms in the cube-root moment factor over primes.
	
	Put $P=P_0$, $L_0=P/2$ and fix
	\[
	s=\frac1{170},\qquad \rho=\frac13+s,\qquad
	\theta=\frac1{10},\qquad \nu=\frac3{500},\qquad u=\frac{24}{25}.
	\]
	As before, $n$ ranges over $n_-,n_+$ and $L=(p+1)/2\geq L_0$.
	For each prime $\ell$ write $x=\log\ell$, $q=\ell^{-\rho}$ and put
	\[
	B_\ell(j)=1-\frac{41}{8000}\frac{x^2q}{(1-q)^2}(1-q^j)
	\quad(j\geq0),\qquad
	D_\ell(a)=\min_{0\leq j\leq a}\ell^{\nu j}B_\ell(j).
	\]
	Define
	\[
	B(m)=\prod_{\ell^j\parallel m}B_\ell(j),\qquad
	D(m)=\prod_{\ell^a\parallel m}D_\ell(a),\qquad
	B_n=(d/L)^\nu D(n).
	\]
	The amplitude depends on $t$ through $B(n/t)$. The normalizing
	constant $B_n$ is the same for all divisors of $n$.
	
	\subsection*{Positivity after inversion}
	The relevant local estimates are
	\begin{equation}\label{eq:osc-local}
		0.955<B_\ell(j)\leq1,\qquad
		\bigl|B_\ell(j)-qe^{-i\theta x}B_\ell(j-1)\bigr|\leq1-q
		\quad(j\geq1).
	\end{equation}
	Indeed, write $\kappa_0=41/40$ and
	\[
	z=\frac{\theta^2x^2q}{(1-q)^2}
	=\frac{\theta^2x^2}{4\sinh^2(\rho x/2)}
	\leq\frac{\theta^2}{\rho^2}<0.087.
	\]
	Then $B_\ell(j)=1-(\kappa_0 z/2)(1-q^j)$, which proves the first
	estimate and gives $B_\ell(0)=1$. Moreover,
	\[
	B_\ell(j)-qB_\ell(j-1)=(1-q)(1-\kappa_0 z/2).
	\]
	On squaring the modulus in \eqref{eq:osc-local} and dividing by $(1-q)^2$, we obtain
	\[
	(1-\kappa_0 z/2)^2+
	\frac{2q B_\ell(j)B_\ell(j-1)(1-\cos(\theta x))}{(1-q)^2}
	\leq (1-\kappa_0 z/2)^2+z\leq1.
	\]
	We used $2(1-\cos r)\leq r^2$ and $\kappa_0^2z/4\leq\kappa_0-1$.
	
	Prescribe the cumulative weight at every divisor $t\mid n$ by
	\[
	V_n(t)=(d/t)^\rho
	\frac{1+uB(n/t)\cos(\theta\log(d/t))}{1+uB_n},
	\qquad
	w_{n,e}=\sum_{e\mid k\mid n}\mu(k/e)V_n(k).
	\]
	Thus $\sum_{t\mid e\mid n}w_{n,e}=V_n(t)$. To see the effect of
	inversion on the cosine, put
	\[
	Z_{n,e}=\prod_{\ell^j\parallel n/e}
	\frac{B_\ell(j)-\ell^{-\rho-i\theta}B_\ell(j-1)}
	{1-\ell^{-\rho}}.
	\]
	Writing the cosine as a real part and factoring the sum over the
	squarefree divisors $k/e$ of $n/e$ gives
	\[
	w_{n,e}=\frac{(d/e)^\rho}{1+uB_n}
	\prod_{\ell\mid n/e}(1-\ell^{-\rho})
	\left(1+u\operatorname{Re}\bigl((d/e)^{i\theta}Z_{n,e}\bigr)\right).
	\]
	By \eqref{eq:osc-local}, $|Z_{n,e}|\leq1$. The last factor is therefore
	at least $1-u>0$, regardless of the phase. Thus $w_{n,e}>0$ for every $e\mid n$, even when $e>d$.
	At $e=n$ both products are empty.
	
	\subsection*{Coverage up to the maximum semiorder}
	We claim that $V_n(t)\geq v(t)$ for $t\mid n$, $t\leq d$, where
	\begin{equation}\label{eq:osc-v}
		v(t)=\min\{22,(d/t)^{31/100}\}.
	\end{equation}
	Write $y=\log(d/t)\geq0$. The choice of the minimum in $D_\ell(a)$
	gives $(n/t)^\nu B(n/t)\geq D(n)$, hence
	\[
	1\geq B(n/t)\geq(t/n)^\nu D(n)\geq B_ne^{-\nu y}.
	\]
	Also $0<B_n\leq1$ since $D_\ell(a)\leq B_\ell(0)=1$ and $d\leq L$.
	When $\cos(\theta y)\geq0$ we deduce
	\[
	V_n(t)\geq e^{\rho y}f(y),\qquad
	f(y)=\tfrac12\bigl(1+e^{-\nu y}\cos(\theta y)\bigr).
	\]
	Indeed, for $0\leq r\leq1$ the ratio $(1+br)/(1+b)$ is nonincreasing
	in $b\geq0$, so we may replace $b=uB_n$ by $1$.
	
	On $[0,10]$ the function $f$ is concave, since
	\[
	2e^{\nu y}f''(y)=(\nu^2-\theta^2)\cos(\theta y)
	+2\nu\theta\sin(\theta y)<0
	\]
	by $\cos(\theta y)\geq\cos 1>0.54$. At zero $f$ equals one, and
	\[
	f(10)>\tfrac12(1+0.94\cdot0.54)>\tfrac34
	>e^{-10(\rho-31/100)}.
	\]
	The convex function $e^{-(\rho-31/100)y}$ therefore lies on or below
	the chord joining the two endpoint values of $f$. This proves
	$V_n(t)\geq e^{31y/100}$ throughout this interval.
	
	On $[10,15]$ the cosine is still nonnegative and
	\[
	2e^{-\rho y}\frac{d}{dy}\bigl(e^{\rho y}f(y)\bigr)
	=\rho+e^{-\nu y}\bigl((\rho-\nu)\cos(\theta y)
	-\theta\sin(\theta y)\bigr)
	\geq \rho-\theta>0.
	\]
	The lower bound at $10$ already exceeds $e^{3.1}>22$.
	For $15\leq y\leq22$, use $\cos(y/10)\geq\cos(2.2)>-0.6$
	and $B(n/t)\leq1$ to get $V_n(t)\geq e^{\rho y}/5>22$.
	Finally, for $y\geq22$ we have
	\[
	V_n(t)\geq\frac{1-u}{1+u}e^{\rho y}=\frac{e^{\rho y}}{49}>22.
	\]
	For the elementary comparisons above, the cosine polynomials of
	degrees six at $1$ and ten at $2.2$ give lower bounds by the
	alternating series test. The cubic Taylor polynomial gives
	$e^{10(\rho-31/100)}>e^{0.29}>4/3$, and the positive series for
	the exponential gives $e^3>20$ through degree eight and $e>2.7$
	through degree four. This proves the claimed coverage.
	
	\subsection*{The cube-root moment}
	Interchanging the two divisor sums in the inversion formula yields
	\[
	\sum_{e\mid n}w_{n,e}e^{1/3}
	=\sum_{t\mid n}t^{1/3}\prod_{\ell\mid t}(1-\ell^{-1/3})V_n(t).
	\]
	For $h=0,1$ put $F_h(n)=\prod_{\ell^a\parallel n}F_{\ell,h}(a)$,
	where
	\begin{align*}
		F_{\ell,0}(a)&=1+(1-\ell^{-1/3})\sum_{j=1}^a\ell^{-sj},\\
		F_{\ell,1}(a)&=B_\ell(a)+(1-\ell^{-1/3})
		\sum_{j=1}^a\ell^{-sj}B_\ell(a-j)e^{-i\theta j\log\ell}.
	\end{align*}
	Factoring the two terms of $V_n(t)$ separately gives
	\[
	A=d^s\sum_n\frac{F_0(n)+u\operatorname{Re}(d^{i\theta}F_1(n))}
	{1+uB_n}.
	\]
	Using $(1+x)^3\geq27x/4$ at $x=uB_n$ and taking absolute values
	only after forming $F_1(n)$, we get
	\[
	A\leq(25/162)^{1/3}d^{s-\nu/3}L^{\nu/3}
	\sum_nD(n)^{-1/3}\bigl(F_0(n)+u|F_1(n)|\bigr).
	\]
	
	For each $h=0,1$ we use one exponent to bound each of the two
	summands separately and another to bound their product. Take upper
	bounds
	\[
	\mathcal P_h(\xi)\geq\prod_\ell\max_{a\in\mathbb Z_{\geq0}}
	\ell^{-\xi a}D_\ell(a)^{-1/3}|F_{\ell,h}(a)|
	\]
	at $\xi=\tau_h,\tau'_h$, where
	\[
	(\tau_0,\tau'_0)=(0.115,0.105),\qquad
	(\tau_1,\tau'_1)=(0.1056,0.0976).
	\]
	Fix $h$ and write $x_n=L^{-\tau_h}D(n)^{-1/3}|F_h(n)|$.
	Each $x_n$ is at most $B=\mathcal P_h(\tau_h)$. Since $n_-$ and
	$n_+$ are coprime, each prime occurs at most once in the product,
	so that
	\[
	x_{n_-}x_{n_+}
	\leq L^{-2\tau_h}(n_-n_+)^{\tau'_h}\mathcal P_h(\tau'_h)
	\leq L_0^{-2(\tau_h-\tau'_h)}\mathcal P_h(\tau'_h).
	\]
	Apply $(B-x_{n_-})(B-x_{n_+})\geq0$ with this same upper bound $B$ to obtain
	\[
	x_{n_-}+x_{n_+}\leq U_h,\qquad
	U_h=\mathcal P_h(\tau_h)+
	\frac{L_0^{-2(\tau_h-\tau'_h)}\mathcal P_h(\tau'_h)}
	{\mathcal P_h(\tau_h)}.
	\]
	This argument justifies using a certified upper bound even in the denominator of the second term.
	
	Since $\tau_0-\tau_1=0.0094$, the sum in the bound for $A$ is at
	most $L^{\tau_0}(U_0+uL_0^{-0.0094}U_1)$. Appendix~\ref{app:cert}
	gives the comparison
	\begin{equation}\label{eq:osc-cert}
		(25/162)^{1/3}\bigl(U_0+uL_0^{-0.0094}U_1\bigr)<19.7.
	\end{equation}
	Inserting $s-\nu/3=33/8500$ and $\tau_0+\nu/3=117/1000$ yields
	\begin{equation}\label{eq:osc-mass}
		A<19.7\,d^{33/8500}L^{117/1000}.
	\end{equation}
	To check the hypothesis on $S$ in Section~\ref{sec:mass}, we use
	the estimate just obtained, Proposition~\ref{prop:prior} and $L\leq p$.
	They give
	\[
	S^3=dA^3
	<20^3(10^7)^{1+99/8500}
	p^{(7/20)(1+99/8500)+351/1000}
	<10^{14}p^{71/100}.
	\]
	As $v$ is nonincreasing and satisfies $v\geq1$ on $[2,d]$, both
	\eqref{eq:new-d} and \eqref{eq:new-mass} now apply.
	
	\section{A Fourier bound for the truncated divisor sum}\label{sec:fourier}
	
	We take $\lambda=5/2$ in \eqref{eq:new-mass} and prove
	$\mathcal R<25d^\eta L^\sigma$, where
	\[
	\eta=7/100,\qquad \sigma=106/1000.
	\]
	The restriction $t\leq d$ prevents the divisor sum from factoring. We first majorize the weight on the logarithmic scale by a nonnegative periodic function. We can then sum over all divisors before passing to the Fourier series, whose individual frequencies give multiplicative sums.
	
	\subsection*{The two ranges of the weight}
	Put $y=\log(d/t)$ and $y_*=(100/31)\log22<10$. Write
	\[
	\frac{\varphi(t)}{t}=d^\eta\frac{\varphi(t)}{t^{1+\eta}}e^{-\eta y}.
	\]
	For $0\leq y<y_*$, \eqref{eq:osc-v} gives $v(t)=e^{0.31y}$.
	By Proposition~\ref{prop:prior}, $d>p^{1/4}>10^{16}$, so
	$t>de^{-10}>10^{10}$. Concavity of the square root in the formula
	of Lemma~\ref{lem:diamond-opt} gives
	\[
	(c_t^\star)^3\leq\left(1+\frac1{3\sqrt{3t}}\right)^3<1+10^{-4}.
	\]
	Expanding $(1-(2/5)e^{-0.31y})^{-2}$, we obtain
	\begin{align*}
		e^{-\eta y}h_{5/2}(e^{0.31y})
		&=\frac{10}{27}\sum_{j\geq0}(j+1)(2/5)^j
		e^{-(0.69+0.31j)y}\\
		&\leq\sum_{j=0}^3w_je^{-a_jy},
	\end{align*}
	where
	\[
	(a_0,a_1,a_2,a_3)=(0.69,1,1.31,1.62),\qquad
	(w_0,w_1,w_2,w_3)=\frac{10}{27}
	(1,4/5,12/25,112/225).
	\]
	Indeed, for $j\geq3$ the exponential is at most $e^{-1.62y}$
	and $\sum_{j\geq3}(j+1)(2/5)^j=112/225$.
	
	For $y\geq y_*$ we have $v(t)=22$ and use the uniform bound
	\[
	(c_t^\star)^3e^{-\eta y}h_{5/2}(22)
	\leq (10/9)^3\frac{125}{54\cdot54^2}<0.0011.
	\]
	
	\subsection*{A nonnegative periodic majorant}
	For $a>0$ extend the exponential from the positive half-line by
	\[
	g_a(x)=
	\begin{cases}
		e^{-ax},&x\geq0,\\
		e^{96x}\displaystyle\sum_{j=0}^5
		\frac{(-(a+96)x)^j}{j!},&x<0.
	\end{cases}
	\]
	Every term on the negative half-line is nonnegative. The Fourier
	transform decays as $O(|z|^{-7})$ at infinity. In fact, integrating
	on the two half-lines and summing a finite geometric progression gives
	\begin{align*}
		\widehat g_a(z)
		&=\int_{\mathbb R}g_a(x)e^{-izx}\,dx\\
		&=\frac1{a+iz}+\sum_{j=0}^5\frac{(a+96)^j}{(96-iz)^{j+1}}
		=\frac{(a+96)^6}{(a+iz)(96-iz)^6}.
	\end{align*}
	The series of translates in the periodization
	\[
	G_a(x)=\sum_{r\in\mathbb Z}g_a(x+16\pi r)
	=\frac1{16\pi}\sum_{k\in\mathbb Z}
	\widehat g_a(k/8)e^{ikx/8}
	\]
	converges uniformly on a period by exponential decay. Integration over
	a period gives the indicated Fourier coefficients. They are absolutely
	summable, so uniqueness of Fourier series for continuous functions gives the second equality. In particular $G_a(x)\geq0$ for all $x$, and the term $r=0$ gives $G_a(x)\geq e^{-ax}$ for $x\geq0$.
	
	Put $G(x)=\sum_{j=0}^3w_jG_{a_j}(x)$. Extending each of the two nonnegative sums to all $t\mid n$ now gives
	\[
	\mathcal R\leq\frac12+
	d^\eta\sum_n\sum_{t\mid n}\frac{\varphi(t)}{t^{1+\eta}}
	\left((1+10^{-4})G(\log(d/t))+0.0011\right).
	\]
	Here the separate $1/2$ is the contribution of the zero fibre in
	\eqref{eq:new-mass}.
	
	\subsection*{The divisor sums at each frequency}
	The Fourier mode $k$ contributes a phase $d^{ik/8}$ and the sum
	\begin{align*}
		Z_k(n)&=\sum_{t\mid n}\frac{\varphi(t)}{t^{1+\eta}}t^{-ik/8}\\
		&=\prod_{\ell^a\parallel n}\left(1+(1-\ell^{-1})
		\sum_{j=1}^a\ell^{-\eta j}e^{-ikj\log\ell/8}\right).
	\end{align*}
	For $k\geq0$ and $\xi>0$ put
	\[
	M_k(\xi)=\prod_\ell\max_{a\in\mathbb Z_{\geq0}}
	\ell^{-\xi a}\left|1+(1-\ell^{-1})\sum_{j=1}^a
	\ell^{-\eta j}e^{ikj\log\ell/8}\right|.
	\]
	For $a\geq1$ the local expression is at most
	$\ell^{-\xi a}/(1-\ell^{-\eta})$, so the maximum exists and equals
	one for all sufficiently large primes. Conjugating the local sum
	leaves its modulus unchanged. For each
	$n$, let $D_{n,k}(\xi)$ be the product of these maxima over primes
	dividing $n$. Then $|Z_k(n)|\leq n^\xi D_{n,k}(\xi)$ and
	$D_{n,k}(\xi)\geq1$ by the choice $a=0$. Coprimality gives
	\[
	D_{n_-,k}(\xi)+D_{n_+,k}(\xi)
	\leq1+D_{n_-,k}(\xi)D_{n_+,k}(\xi)\leq1+M_k(\xi).
	\]
	We may optimize the exponent separately at every frequency. Set
	\[
	\mathcal T=\{106,96,90,83,79,74\}/1000,\qquad
	Q_k=\min_{\xi\in\mathcal T}L_0^{-(\sigma-\xi)}(1+M_k(\xi)).
	\]
	Since $L^{\xi-\sigma}\leq L_0^{\xi-\sigma}$ for $\xi\in\mathcal T$, we have
	\[
	L^{-\sigma}\sum_n|Z_k(n)|\leq Q_k\leq1+M_0(\sigma).
	\]
	The last inequality follows by taking $\xi=\sigma$ and applying the
	triangle inequality to each local sum.
	
	\subsection*{Summing the frequencies}
	For $k\geq0$ let
	\[
	T_k=\sum_{j=0}^3w_j|\widehat g_{a_j}(k/8)|
	=\sum_{j=0}^3 w_j
	\frac{(a_j+96)^6}
	{\sqrt{a_j^2+(k/8)^2}\,(96^2+(k/8)^2)^3}.
	\]
	Absolute convergence permits termwise summation over the divisors.
	Pairing opposite frequencies and counting zero once yields
	\[
	L^{-\sigma}\sum_n\sum_{t\mid n}\frac{\varphi(t)}{t^{1+\eta}}
	G(\log(d/t))
	\leq\frac{Q_0T_0+2\sum_{k\geq1}Q_kT_k}{16\pi}.
	\]
	Appendix~\ref{app:cert} gives
	\begin{equation}\label{eq:fourier-cert}
		1+M_0(\sigma)<610.
	\end{equation}
	For $k>0$ we have $T_k\leq\sum_jw_j(a_j+96)^6(8/k)^7$.
	Thus, for $m=1400$, the contribution of both signs of $k$ with
	$|k|>m$ is at most
	\[
	\frac{2\cdot610\cdot8^7}{16\pi}\sum_{j=0}^3w_j(a_j+96)^6
	\int_m^\infty x^{-7}\,dx
	=\frac{610}{6\pi}\sum_{j=0}^3w_j
	\left(\frac{a_j+96}{m/8}\right)^6.
	\]
	Appendix~\ref{app:cert} bounds the finite sum together with this tail by
	\begin{equation}\label{eq:fourier-tail}
		\frac{Q_0T_0+2\sum_{k=1}^m Q_kT_k}{16\pi}
		+\frac{610}{6\pi}\sum_{j=0}^3w_j
		\left(\frac{a_j+96}{m/8}\right)^6
		<24.25.
	\end{equation}
	For the constant term $0.0011$ in the majorant we use
	$\sum_n Z_0(n)<610L^\sigma$ by \eqref{eq:fourier-cert}.
	Finally $1/2<0.001d^\eta L^\sigma$ since $d\geq1$ and
	$L\geq L_0$. Combining the three contributions gives
	\[
	\mathcal R
	\leq d^\eta L^\sigma
	\left((1+10^{-4})24.25+0.0011\cdot610+0.001\right)
	<25d^\eta L^\sigma.
	\]
	
	\section{Completion of the proof of Theorem~\ref{thm:main}}\label{sec:end}
	\begin{proof}[Proof of Theorem~\ref{thm:main}]
		Suppose that $\B=X^*(p)\setminus\C$ is nonempty for some prime
		$p\geq P=3\cdot10^{67}$. By \eqref{eq:new-d} and \eqref{eq:new-mass},
		using $S^3=dA^3$, we have
		\[
		d\leq KA^3,\qquad p\leq\frac K2dA^3\mathcal R,\qquad K=27/4.
		\]
		Put $s_*=33/8500$, $\tau_*=117/1000$ and $E=K(197/10)^3$.
		Substituting \eqref{eq:osc-mass} and the estimate for $\mathcal R$
		from Section~\ref{sec:fourier} gives
		\[
		d^{1-3s_*}<EL^{3\tau_*},\qquad
		p<\frac{25}{2}E\,d^{1+3s_*+\eta}L^{3\tau_*+\sigma}.
		\]
		Both exponents of $d$ are positive. Raising the first inequality
		to the power $(1+3s_*+\eta)/(1-3s_*)$ and using it in the second
		eliminates $d$. We obtain
		\[
		p<\frac{25}{2}E^b L^\kappa,\qquad
		b=\frac{2+\eta}{1-3s_*}=\frac{17595}{8401},\qquad
		\kappa=\sigma+3\tau_*b=\frac{7066351}{8401000}<1.
		\]
		The logarithmic difference
		\[
		\Delta(x)=\log x-\log(25/2)-b\log E-\kappa\log((x+1)/2)
		\]
		would consequently satisfy $\Delta(p)<0$. Yet
		$\Delta'(x)=1/x-\kappa/(x+1)>0$ for $x>0$. At the left endpoint,
		Appendix~\ref{app:cert} uses the larger constant $E'=(1+10^{-4})E$
		and gives
		\[
		\Delta(P)>\log P-\log(25/2)-b\log E'-\kappa\log((P+1)/2)>0.0135,
		\]
		where the first inequality uses $b>0$. Hence $\Delta(p)>0$ for
		every $p\geq P$, a contradiction.
		
		Thus $\C=X^*(p)$. Since $H=\Gamma S_3$ and every permutation
		fixes $(3,3,3)$, the $\Gamma$-orbit of $(3,3,3)$ is the whole
		of $X^*(p)$.
	\end{proof}
	
	\clearpage
	\partheading{Part II. The finite range}
	\section{From one rank to one congruence}\label{sec:rank}
	
	We now work with a single prime $\ell\ge5$. Throughout Part II put
	\[
	N=4\ell,\qquad m=N-2,\qquad r=(\ell-1)/2,\qquad X=x^2,\quad Y=y^2,\quad Z=z^2 .
	\]
	We call $p$ \emph{exceptional} if $\Gamma=\langle R_x,R_y,R_z\rangle$ has more than one orbit on $X^*(p)$. We use Martin's polynomial reduction and rank method \cite{MartinRank}. Following Tang \cite[Sections~4--6]{Tang}, we construct the filtered relations directly in characteristic $p$. This avoids the lift of orbits to characteristic zero with preservation of cardinality used in the proof of \cite[Proposition~6.21]{MartinRank}. We give a constant-term proof of the upper-coefficient formula and determine the remaining moments by counting points over primitive traces.
	
	\subsection*{Rows and projection}
	Define a linear map $\Phi$ from polynomials in $x,y,z$ to polynomials in $x$ by the following rules on monomials. If all three variables occur, replace a factor $xyz$ by $x^2+y^2+z^2$. If exactly two occur, make the substitution
	\[
	x^{a+1}y^{b+1}\ \longmapsto\ 2x^a y^b z\qquad (a,b\ge0)
	\]
	or the corresponding rule for the other two pairs. Repeat until only pure powers and constants remain, then write every pure power as a power of $x$. Each step decreases total degree. The construction is invariant under permutations. It annihilates all multiples of the surface equation by its first rule. It is also invariant under $R_z$. Indeed, modulo the surface equation every polynomial has the form $A(x,y)+zB(x,y)$. By the second rule $\Phi$ annihilates its difference $(2z-xy)B(x,y)$ from its transform under $R_z$. The same holds for $R_x,R_y$. Each step preserves the property that the three exponents have the same parity. Thus $\Phi$ maps polynomials in $X,Y,Z$ to polynomials in $X$.
	
	For $t\ge1$ put
	\[
	F_t(x,y)=\sum_{j=0}^t
	\left(\binom{t+j}{2j}+\binom{t+j-1}{2j}\right)
	(X-4)^j(-X)^{t-j}Y^j ,
	\]
	where a binomial coefficient outside its range is zero. At level $t=k\ell$ the four filters are
	\[
	G_1=1,\qquad G_2=X,\qquad G_3=X-1,\qquad G_4=X(X-2).
	\]
	For $1\le k\le4$ consider the rows
	\[
	R_{k,b}=\left([X^j]\Phi(X^bG_kF_{k\ell})\right)_{3\le j\le N},
	\qquad 0\le b<kr .
	\]
	The rank test uses only the coefficients of $X^3,\ldots,X^N$. The \emph{fixed selection} consists of all rows with $k\le3$ and the rows with $k=4$, $0\le b\le\ell+1$, in lexicographic order of $(k,b)$. This gives $m+1$ rows. Section~\ref{sec:compress} also uses linear combinations of rows from the full family.
	
	\begin{prop}[Single-parameter criterion]\label{prop:single}
		Let $p>2N$ be prime. If the rows $R_{k,b}$ have rank $m$ over $\F_p$, then
		\begin{equation}\label{eq:exception}
			p\text{ exceptional}\quad\Longrightarrow\quad p\equiv\pm1\pmod{2\ell}.
		\end{equation}
		In particular, it suffices to check the rank hypothesis on the fixed selection.
	\end{prop}
	
	\subsection*{Relations on the finite surface}
	To prove Proposition~\ref{prop:single}, suppose throughout this section that $p>2N$ is prime and $p\not\equiv\pm1\pmod{2\ell}$, or equivalently $\ell\nmid(p-1)(p+1)$. We shall prove transitivity under the rank hypothesis. Write $K=\K$ and
	\[
	\mathcal X=X^*(p)\cup\{(0,0,0)\},\qquad \widetilde\Gamma=\langle H,\V\rangle .
	\]
	We call the $\widetilde\Gamma$-orbits in $\mathcal X$ \emph{enlarged orbits}. A \emph{relation} is a polynomial in $K[x,y,z]$ whose sum over each enlarged orbit is zero in $K$. Reduction by $\Phi$ preserves each of these sums. For the two-variable step, invariance under $R_z$ gives equal sums for $x^a y^b z$ and $x^a y^b(xy-z)$. The other steps use the equation and coordinate permutations.
	
	For $x=w+w^{-1}$ with $w\in K^\times$, put
	\begin{equation}\label{eq:eigenUV}
		U=wy-z,\qquad V=w^{-1}y-z,\qquad UV=-X .
	\end{equation}
	The last equality holds on the surface. The two quantities $U,-V$ have sum $(w-w^{-1})y$ and product $X$. Their power sums obey the recurrence $S_n=(w-w^{-1})y S_{n-1}-XS_{n-2}$, with $S_0=2$, $S_1=(w-w^{-1})y$. Writing $d=(w-w^{-1})y$, the generating function is
	\[
	\sum_{n\ge0}S_n u^n=\frac{2-du}{1-du+Xu^2}
	=\frac{1}{1-du+Xu^2}+1-\frac{Xu^2}{1-du+Xu^2}.
	\]
	In the expansion of $(1-du+Xu^2)^{-1}$ the coefficient of $d^{2j}(-X)^{t-j}u^{2t}$ is $\binom{t+j}{2j}$. The last fraction contributes a further $\binom{t+j-1}{2j}$. As $d^2=(X-4)Y$, we obtain $F_t=U^{2t}+V^{2t}$. The rotation $\rho_x$ multiplies $U,V$ by $w^{-1},w$, respectively.
	
	\begin{lem}\label{lem:filter}
		If $g\in K[X]$ vanishes at every $\beta_w=(w+w^{-1})^2$ for which
		\[
		w^{2t}=1,\qquad w\ne\pm1,\qquad w+w^{-1}\in\F_p ,
		\]
		then $\Phi(g(X)F_t)$ is a relation. In particular, each polynomial defining a row $R_{k,b}$ is a relation under the standing congruence assumption.
	\end{lem}
	\begin{proof}
		On a nonparabolic fibre with $w^{2t}\ne1$, the sums of $U^{2t}$ and $V^{2t}$ over each rotation orbit vanish by invariance under $\rho_x$. This applies also at $x=0$. If $w^{2t}=1$ the multiplier vanishes. At $x=2\epsilon$ with $\epsilon=\pm1$ the fibre is a union of lines $z-\epsilon y=b$ with $b^2=-4$, or is empty. On each line $\rho_x^2$ translates $y$ by $2\epsilon b$, so all $p$ points belong to the same enlarged orbit. Here $F_t=2(-4)^t$ is constant and the sum on each line vanishes.
		
		For $t=k\ell$ a rational trace forces the order of $w$ to divide $p-1$ or $p+1$. Thus $w^{2t}=1$ implies $w^{2k}=1$. For $w\ne\pm1$ the possible squared traces for $k=1,2,3,4$ lie respectively in $\varnothing,\{0\},\{1\},\{0,2\}$. These are exactly the roots prescribed by $G_k$.
	\end{proof}
	
	\subsection*{The upper coefficients of a reduced polynomial}
	We need a degree bound for arbitrary multipliers, including those that do not yield relations. The following formula specializes Tang's upper-coefficient formula \cite[Theorem~5.2]{Tang} to even powers on the classical surface. It builds on Martin's work \cite[Section~6]{MartinRank}. We give a proof by constant terms.
	
	Write $\beta_w=(w+w^{-1})^2$ and let $\eta=(1-4/T^2)^{-1/2}$ be expanded at infinity with constant term one. Put
	\[
	Q_{t,g}(T)=\left.\Phi(g(x^2)F_t)\right|_{x=T}.
	\]
	\begin{lem}\label{lem:upper}
		Let $t\ge1$ and work over any algebraically closed field of characteristic zero or characteristic $p>2t$. If $\deg g\le\lfloor t/2\rfloor$, then $\deg_T Q_{t,g}\le 2t$. For $0\le j<t/2$ one has
		\begin{equation}\label{eq:upper}
			[T^{2t-2j}](\eta Q_{t,g})=
			\frac{(-1)^j}{2t}\binom{2t-j-1}{j}
			\sum_{w^{2t}=1}g(\beta_w)(\beta_w-4)^{t-j}\beta_w^j .
		\end{equation}
	\end{lem}
	
	\begin{proof}
		Write $\operatorname{CT}_v$ for the constant Laurent coefficient in $v$, and $\deg_\infty$ for the largest exponent of $T$ in a series at infinity. Choose $\nu+\nu^{-1}=T$ with $\nu=T+O(T^{-1})$ and set
		\[
		E_z f=\operatorname{CT}_v f\bigl(\eta(v+v^{-1}),
		\eta(\nu v+\nu^{-1}v^{-1}),T\bigr).
		\]
		Use cyclic permutations for $E_x,E_y$. These substitutions satisfy the surface equation. The substitutions $v\mapsto v^{-1}$ and $v\mapsto\nu^{-1}v^{-1}$ show that $E_z$ is invariant under $R_y$ and the interchange of $x$ and $y$, respectively, hence also under $R_x$. We use $E_z R_z f$ to mean $E_z(f\circ R_z)$.
		
		For $f=x^a y^b z^c$ we have
		\begin{equation}\label{eq:degE}
			\deg_\infty E_z f\le c+\min(a,b),\qquad
			\deg_\infty E_z R_z f\le (a+b)/2 .
		\end{equation}
		In the first estimate a power of $\nu$ coming from $y^b$ must be balanced by the opposite power of $v$ from $x^a$. For the second, replace $v$ by $T^{-1/2}v$ in a formal extension. The constant term is unchanged, both $x,y$ have degree at most $1/2$, and the terms of degree one in $xy-T$ cancel.
		
		Put $\mathcal E_z=E_x+E_y+E_z+E_zR_z$. We claim that
		\begin{equation}\label{eq:fourE}
			\deg_\infty\bigl((\Phi f)(T)-\mathcal E_z f\bigr)\le t
			\quad\text{if}\quad a+c\le 2t,\quad b+c\le 2t.
		\end{equation}
		Induct on $a+b+c$. For a pure power the term with that coordinate fixed gives the required power of $T$ and the remaining terms have degree at most $t$ by \eqref{eq:degE}. Constants are harmless. Neither reduction rule increases $a+c$ or $b+c$. The substitution for $xyz$ holds in every summand. The reduction of $xy$ with $c=0$ holds exactly because $\mathcal E_z$ is invariant under $R_z$. For $x^az^c$ with $a,c>0$ the replacement by $2x^{a-1}yz^{c-1}$ holds exactly in $E_x,E_z$ by $R_y$-invariance. For $E_y$ the two bounds are $\min(a,c)$ and $1+\min(a-1,c-1)$, both at most $t$. For $E_zR_z$ the bound is $a/2$ on both sides. Exchanging $x,y$ proves the remaining case.
		
		We now choose a basis of multipliers. With $x=w+w^{-1}$ and $U,V$ as in \eqref{eq:eigenUV}, put
		\[
		\mathcal H_s=w^{-s}U^{2t}+w^s V^{2t},\qquad C_s(\beta_w)=(w^s+w^{-s})/2
		\]
		for even integers $s$. Invariance under $w\mapsto w^{-1}$ makes $\mathcal H_s$ a polynomial in $x,y,z$. As $s$ is even, $C_s$ is a polynomial in $x^2$. The maps $R_z$ and $(y,z)\mapsto(z,y)$ send $\mathcal H_s$ to $\mathcal H_{-s}$ and $\mathcal H_{2t-s}$, respectively. Averaging $\mathcal H_s$ and $\mathcal H_{-s}$ gives $C_s(x^2)F_t$, so $\Phi(\mathcal H_s)=\Phi(C_s(x^2)F_t)$. The $C_s$ with even $s$ in $[0,t]$ form a basis of the multiplier space since their degrees are $s/2$.
		
		For these $s$, the coefficient of $y^bz^c$ in $\mathcal H_s$ vanishes unless $b+c=2t$, in which case it is a scalar multiple of $w^{b-s}+w^{s-b}$. Thus $a\le |b-s|$ in each monomial $x^ay^bz^c$. When $b\ge s$, \eqref{eq:fourE} applies. When $b<s$, we have $a+b\le s$, so the version with $y,z$ exchanged applies. We may still use $\mathcal E_z$. Indeed $E_zR_z$ has degree at most $(a+b)/2$, while $E_yR_y$ has degree at most $a+b$. For the latter bound choose $z=\eta(v+v^{-1})$ in $E_y$, so $z$ has degree zero and $x,xz-T$ have degree at most one.
		
		In $E_x$ take $w=\nu$. Then $U=\eta(\nu-\nu^{-1})v^{-1}$ and $V=-\eta(\nu-\nu^{-1})v$, so $E_x \mathcal H_s=0$. Interchanging $y$ and $z$ gives
		\[
		E_z \mathcal H_s=E_y \mathcal H_{2t-s},\qquad E_z R_z \mathcal H_s=E_y \mathcal H_{2t+s}.
		\]
		By $R_z$-invariance of $E_y$ we may replace $\mathcal H_{s'}$ by $C_{s'}(x^2)F_t$ for each even index $s'$. Write $F_t(x,y)=\mathcal F_t(x^2,y)$ and put $A=\eta^2(v+v^{-1})^2$. In $E_y$ we interchange the two free variables so that $x^2=A$. The identity
		$C_s+C_{2t-s}+C_{2t+s}=(1+2C_{2t})C_s$
		and linearity now give
		\[
		Q_{t,g}(T)=\operatorname{CT}_v
		\bigl((1+2C_{2t}(A))g(A)\mathcal F_t(A,T)\bigr)+O(T^t).
		\]
		Here $O(T^d)$ denotes a series of degree at most $d$. In particular $\deg Q_{t,g}\le 2t$.
		
		To compute the constant term put $B=(w+w^{-1})^2$. For any polynomial $P$ we have
		\begin{equation}\label{eq:changeCT}
			\eta\,\operatorname{CT}_v P(A)
			=\operatorname{CT}_w\frac{P(B)}{\sqrt{1-4B/((B-4)T^2)}}.
		\end{equation}
		Expand first at $T=\infty$ and then at $w=0$. Indeed
		\[
		\operatorname{CT}_w B^n J(B^{-1})
		=[u^n]\frac{J(u)}{\sqrt{1-4u}}
		\]
		for $n\ge0$ and a power series $J$, since $\operatorname{CT}_w B^a=\binom{2a}{a}$ for $a\ge0$ and is zero for $a<0$. With $J(u)=(1-4/((1-4u)T^2))^{-1/2}$ the coefficient is $\binom{2n}{n}\eta^{2n+1}$, proving \eqref{eq:changeCT} on monomials. Polynomial coefficients in $T$ are allowed.
		
		Let $D=(w-w^{-1})T$, $\xi+\xi'=D$, $\xi\xi'=B$, with $\xi=D+O(T^{-1})$. Then $\mathcal F_t(B,T)=\xi^{2t}+(\xi')^{2t}$ and the square root in \eqref{eq:changeCT} is $(\xi-\xi')/D$. Consequently
		\[
		\begin{aligned}
			\frac{\mathcal F_t(B,T)}{\sqrt{1-4B/((B-4)T^2)}}
			&=D\frac{\xi^{2t}-(\xi')^{2t}}{\xi-\xi'}+O(T^{-2t})\\
			&=\sum_{j=0}^{t-1}(-1)^j\binom{2t-1-j}{j}B^jD^{2t-2j}+O(T^{-2t}).
		\end{aligned}
		\]
		The last equality follows by the recurrence with characteristic polynomial $u^2-Du+B$. The Laurent polynomial $g(B)B^j(B-4)^{t-j}$ has exponents between $-3t$ and $3t$. Multiplication by $1+2C_{2t}(B)=1+w^{2t}+w^{-2t}$ and extraction of the constant term therefore sum exactly its coefficients at multiples of $2t$. This is its average over the $2t$-th roots of unity. Since $\eta$ has degree zero, the earlier error cannot affect degrees above $t$. This proves \eqref{eq:upper}.
	\end{proof}
	
	\subsection*{Filling the degrees above the matrix}
	Put $h=(p-1)/2$. We still assume $p\not\equiv\pm1\bmod 2\ell$. Since $p>2N$, we have $h\ge N$, and equality would give $p=8\ell+1$, contrary to our assumption. For $2t<p$ write
	\[
	\B_t=\{\beta_w:w^{2t}=1\}=\{2+v+v^{-1}:v^t=1\}.
	\]
	Inversion pairs the elements of $\mu_t$ except for $1$ and, for even $t$, $-1$. Hence $|\B_t|=\lfloor t/2\rfloor+1$. Every value other than $0,4$ occurs four times in the sum in \eqref{eq:upper}.
	
	\begin{lem}\label{lem:fill}
		For every integer $N<n<h$ there is a relation in $K[X]$ of degree exactly $n$.
	\end{lem}
	\begin{proof}
		First suppose $2n$ divides neither $p-1$ nor $p+1$. Take $t=n$ and $w$ of order $2n$. The two traces with square $\beta_w$ are opposite. If either lay in $\F_p$, we would have $w^p=w^{\pm1}$, contrary to our choice of $n$. Interpolate $g$ of degree at most $\lfloor n/2\rfloor$ with value one at $\beta_w$ and zero on the rest of $\B_n$. Lemma~\ref{lem:filter} applies. By \eqref{eq:upper} the coefficient of $X^n$ is $2(\beta_w-4)^n/n\ne0$.
		
		Otherwise $2n$ is a proper divisor of $p-1$ or $p+1$, so $n\le(p+1)/4$. Put
		\[
		u=\lceil n/\ell\rceil,\qquad t=\ell u,\qquad s=t-n .
		\]
		Then $u\ge5$, $0\le s<\ell$, $s<t/2$, and $2t\le(p+1)/2+2(\ell-1)<p$. If $w^{2t}=1$ and $w+w^{-1}\in\F_p$, then $w^{2u}=1$, since $\ell$ divides neither $p-1$ nor $p+1$. The set
		\[
		\B_t\setminus\B_u\quad\text{has size}\quad
		\lfloor t/2\rfloor-\lfloor u/2\rfloor=u(\ell-1)/2\ge s+1 .
		\]
		It contains neither $0$ nor $4$. Choose $s+1$ distinct elements $\beta$ of this difference. Prescribe $g=0$ at the remaining nodes of $\B_t$. At the chosen nodes prescribe its values by
		\[
		\sum_\beta g(\beta)(\beta-4)^t
		\left(\frac{\beta}{\beta-4}\right)^j
		=\begin{cases}0&0\le j<s,\\1&j=s.\end{cases}
		\]
		The arguments $\beta/(\beta-4)$ are distinct and the diagonal factors are nonzero. This is an invertible Vandermonde system over $K$. Interpolation again gives $\deg g\le\lfloor t/2\rfloor$. Since $g$ vanishes on $\B_u$, Lemma~\ref{lem:filter} makes $\Phi(g(X)F_t)$ a relation. Each chosen node occurs four times in \eqref{eq:upper}. Thus the first $s$ upper coefficients vanish and the next is nonzero, since $2t<p$ makes the binomial coefficient a unit. As $\eta=1+O(T^{-2})$, the same is true before multiplication by $\eta$. This gives degree $t-s=n$ in $X$.
	\end{proof}
	
	\subsection*{The remaining moments}
	For $\mathcal A\subseteq\mathcal X$ define $S_{\mathcal A}(f)=\sum_{(x,y,z)\in\mathcal A}f(x^2)$ and let $n_{\mathcal A}(a)$ count its points with $x=a$. For $a\ne0$ and $\V$-invariant $\mathcal A$, the two counts at $a,-a$ coincide. On $K[X]_{\le h}$ introduce the functionals
	\[
	L(f)=[X]f-12[X^2]f,\qquad M(f)=[X^h]f .
	\]
	This space identifies by interpolation with the $K$-valued functions on the $h+1$ squares in $\F_p$, including zero. We take all spans and annihilators over $K$, so no descent of the interpolating polynomials is needed.
	
	\begin{lem}\label{lem:dual}
		Suppose $p\not\equiv\pm1\pmod{2\ell}$ and the rank hypothesis of Proposition~\ref{prop:single} holds. Then every enlarged orbit $\mathcal O$ satisfies
		\[
		S_{\mathcal O}\in\langle S_{\{0\}},S_{\mathcal X}, L,M\rangle_K ,
		\]
		where $\{0\}$ denotes the origin.
	\end{lem}
	\begin{proof}
		For $t=k\ell$, the multiplier $X^bG_k$ has degree at most $\lfloor t/2\rfloor$. By Lemmas~\ref{lem:filter} and~\ref{lem:upper}, the rows record the coefficients of $X^3,\ldots,X^N$ of relations of degree at most $N$. A nonzero minor of order $N-2$ remains nonzero over $K$, giving $N-2$ independent relations. Lemma~\ref{lem:fill} gives another $h-1-N$ relations independent modulo this space, by their distinct degrees. Their combined span $W$ has dimension $h-3$.
		
		By construction $M$ and all enlarged orbit sums annihilate $W$. To see that $L$ does as well, consider a monomial of total degree at least five in $x,y,z$ with exponents of the same parity. We claim that $L$ annihilates its reduction. At degree five the only pattern is $(3,1,1)$, with reduction $X^2+12X$. At higher degrees the assertion follows by induction since every step lowers the degree by one, and surviving pure powers have even degree at least six. Every term in $g(X)F_t$ used here has total degree at least $2t$. Thus the four functionals displayed in the statement annihilate $W$.
		
		To prove their independence consider
		\[
		I_a(X)=\frac1h\sum_{j=1}^h X^j a^{-2j}\qquad (a\in\F_p^\times).
		\]
		On squares this is the indicator of $a^2$. In particular
		\[
		S_{\mathcal A}(I_a)=2n_{\mathcal A}(a),\qquad
		hL(I_a)=a^{-2}-12a^{-4},\qquad hM(I_a)=1
		\]
		for the invariant sets in question. Take $Q\in\{p-1,p+1\}$ with $Q=2d$ and $d$ odd. Then $d\ge21$ and $\varphi(d)\ge10$. Indeed, an odd integer with totient at most eight can only have prime factors $3,5,7$, and the product formula leaves just $1,3,5,7,9,15$. Traces $a=w+w^{-1}$ of elements of order $Q$ give $\varphi(d)/2\ge5$ distinct squares. Inversion preserves the trace, while $-w$ has order $d$. For each such trace the full fibre is a single rotation orbit of size $Q$ by \eqref{eq:fibre}. Hence $n_{\mathcal X}(a)=Q$ there. At $a=2$ the count is zero modulo $p$ by the description of the lines.
		
		Given a linear dependence, evaluation at the $I_a$ for the traces of order $Q$ gives a polynomial of degree at most two in $a^{-2}$ with at least five roots. Its quadratic coefficient forces the coefficient of $L$ to be zero. Evaluation at $I_2$ then removes $M$, and $Q\ne0$ in $K$ removes $S_{\mathcal X}$. The origin functional is nonzero. The four independent functionals therefore span the annihilator of $W$, which has dimension four.
	\end{proof}
	
	\begin{proof}[Proof of Proposition~\ref{prop:single}]
		By applying Lemma~\ref{lem:dual} to the indicators $I_a$, we obtain, for each enlarged orbit $\mathcal O$, constants $c,b,e\in K$ such that
		\[
		n_{\mathcal O}(a)=c\,n_{\mathcal X}(a)+b+e(a^{-2}-12a^{-4})
		\quad\text{in }K\quad (a\ne0).
		\]
		For the traces of order $Q$ used in Lemma~\ref{lem:dual}, we have $n_{\mathcal X}(a)=Q$ and $n_{\mathcal O}(a)\in\{0,Q\}$. If $e\ne0$, the quadratic on the right could take values in $\{0,Q\}$ for at most four distinct values of $a^{-2}$. There are at least five, so $e=0$. Each line at $a=2$ is contained in an orbit, so $n_{\mathcal O}(2)$ is zero modulo $p$ and $b=0$.
		
		Fix one of the fibres of order $Q$. Any enlarged orbit disjoint from it has $c=0$. For $a\notin\{0,2,-2\}$ its count is then divisible by $p$, at most $p+1$ and even, since $(y,z)\mapsto(-y,-z)$ acts freely on this fibre. The count must be zero. Each parabolic line contains a point with the fixed trace as its second coordinate. A permutation puts this point on the fixed fibre. Since $\rho_x^2$ is transitive on the line, the entire line belongs to the orbit of the fixed fibre. In a disjoint orbit the first coordinate must therefore vanish identically. By permutation invariance this leaves only the origin. We have proved transitivity on $X^*(p)$ for $\widetilde\Gamma$.
		
		Finally let $\mathcal R=\Gamma(3,3,3)$. Since $H=\Gamma S_3$ and permutations fix the root, $\mathcal R$ is $H$-invariant and $\V\mathcal R=X^*(p)$. Choose the other torus order $Q'\in\{p-1,p+1\}$, divisible by four. Since $\V\mathcal R=X^*(p)$, some point of $\mathcal R$ has first coordinate equal up to sign to a trace of order $Q'$. Either sign still gives order $Q'$ since $4\mid Q'$. On this fibre $\rho_x^{Q'/2}$ changes the signs of $y,z$, and it belongs to $\Gamma$ since $\rho_x^2=R_zR_y$. This double sign change thus takes one point of $\mathcal R$ into $\mathcal R$. As it commutes with $\Gamma$, it preserves the entire orbit. Conjugating by permutations gives all of $\V$. We obtain $\mathcal R=X^*(p)$, proving \eqref{eq:exception}.
	\end{proof}
	
	\section{Reducing the number of columns}\label{sec:compress}
	The criterion just proved admits a smaller integer test. We exhibit rows whose leading coefficients are units in every characteristic of interest. For $\ell=199$ this leaves $99$ columns out of $794$. We test the remaining columns together, since some leading degrees occur more than once.
	
	\subsection*{A basis with prescribed leading terms}
	In this section all polynomials and reductions are over $\mathbb Z$ unless otherwise specified. Fix $1\le k\le4$, put $t=k\ell$, $m_k=kr$, and use $\B_t$ over $\mathbb C$. Define $L_j$ by
	\[
	L_j(2+v+v^{-1})=v^j+v^{-j}.
	\]
	Thus $L_0=2$, $L_1=X-2$ and $L_{j+1}=(X-2)L_j-L_{j-1}$. The monic polynomial
	\[
	A_k=1+\sum_{j=1}^r L_{kj}
	\quad\text{satisfies}\quad
	A_k(2+v+v^{-1})=v^{-m_k}\frac{v^t-1}{v^k-1}.
	\]
	It has degree $m_k$, value $\ell$ at $4$, and simple roots precisely $\B_t\setminus\B_k$. Indeed these are $m_k$ distinct zeros by the inversion count. Set
	\[
	U_k=\frac{A_k-\ell}{X-4},\qquad
	H_i=\operatorname{rem}_{A_k}\bigl(L_{\lfloor t/2\rfloor} U_k^{\,t-i}\bigr)
	\qquad(0\le i<m_k).
	\]
	We suppress the index $k$ on $H_i$ and write $\operatorname{rem}_{A_k}$ for the remainder on division by the monic polynomial $A_k$. Since $\deg G_k=\lfloor k/2\rfloor$, we have $\deg(G_kH_i)\le\lfloor t/2\rfloor-1$. The corresponding projections are integer combinations of the original rows.
	
	\begin{lem}\label{lem:leading}
		Write $\nu_k=1$ for odd $k$ and $\nu_k=2$ for even $k$. The polynomial $(-1)^t\Phi(G_k H_i F_t)$ has degree $t-i$ in $X$, with leading coefficient
		\begin{equation}\label{eq:pivot}
			-2\nu_k\,4^i\ell^{\,t-i-1}\binom{2t-i-1}{i}.
		\end{equation}
		All prime divisors of this integer are at most $2N$.
	\end{lem}
	\begin{proof}
		Write $\beta=2+v+v^{-1}$ for a root of $A_k$. Then $v^t=1$, $v^k\ne1$, and $v\ne\pm1$. Differentiation gives
		\[
		A_k'(\beta)=\frac{t\,v^{1-m_k}}{(v^2-1)(v^k-1)},\qquad
		G_k(\beta)L_{\lfloor t/2\rfloor}(\beta)A_k'(\beta)=\frac{\nu_k t}{\beta-4}.
		\]
		For the second identity, $v^{-m_k}L_{\lfloor t/2\rfloor}(\beta)$ is respectively $1+v,2v,v(1+v),2v^2$ for $k=1,2,3,4$. Substitute the four filters and use $\beta-4=(v-1)^2/v$.
		
		Apply \eqref{eq:upper} to $g=G_k H_i$ and $0\le j\le i<t/2$. In the root sum the nodes of $\B_k$ contribute zero, either by $G_k$ or by the factor $(\beta-4)^{t-j}$. Every remaining node occurs four times. Since $U_k(\beta)=-\ell/(\beta-4)$, the sum is
		\[
		4\nu_k t(-\ell)^{t-i}
		\sum_{A_k(\beta)=0}
		\frac{\beta^j(\beta-4)^{i-j-1}}{A_k'(\beta)} .
		\]
		For $j<i$ the last sum is zero. It is the coefficient of $X^{m_k-1}$ in the Lagrange interpolation polynomial for $X^j(X-4)^{i-j-1}$ of degree $i-1<m_k-1$. At $j=i$ the sum is $-4^i/A_k(4)=-4^i/\ell$, by evaluating the partial fractions of $X^i/A_k(X)$ at $4$. Substitution gives \eqref{eq:pivot}, including the sign. Multiplication by $\eta$ preserves the first nonzero term. The binomial coefficient divides $(2t-i-1)!$, proving the last assertion.
	\end{proof}
	
	For each fixed $k$, the coefficient vectors of the $H_i$ form a basis of $\F_p^{m_k}$ for every prime $p>2N$. Indeed their images are independent after projection, since the smallest leading degree $t-m_k+1$ is at least three. In particular we may divide each $H_i$ by its positive content, then each projected row by its own content, since both divide \eqref{eq:pivot}. To generate the $H_i$ before normalization, start at any index by binary powering modulo $A_k$, then use
	\[
	H_{i+1}=\operatorname{rem}_{A_k}\bigl((4-X)H_i\bigr)/\ell .
	\]
	The division is exact coefficient by coefficient because $(4-X)U_k\equiv\ell\bmod A_k$.
	
	\subsection*{Elimination over every required field}
	As pivots take all rows for $k=1,2$ and the rows with $0\le i<\ell$ for $k=3,4$. By Lemma~\ref{lem:leading} their leading degrees fill the four disjoint intervals
	\[
	[r+2,\ell],\qquad [\ell+2,2\ell],\qquad
	[2\ell+1,3\ell],\qquad [3\ell+1,4\ell].
	\]
	The remaining indices are
	\[
	J=\{3,\ldots,r+1\}\cup\{\ell+1\},\qquad |J|=r.
	\]
	At level three there are $r-1$ further rows, and at level four there are $\ell-2$. All of them have degree at most $3\ell$. Consequently the $\ell$ pivot rows at level four never enter the reduction of a remaining row. Their existence, degrees and invertible leading coefficients suffice.
	
	For a positive integer $a$ let $\rho_L(a)$ denote the result of removing from $a$ all prime factors at most $L$, with multiplicity. Choose the sign of each pivot row so that its leading coefficient is positive. For a residual row $f$, process pivot degrees in decreasing order. With pivot $v$ of degree $j$, let $b=v_j>0$, $a=f_j$ and $d=\gcd(a,b)$. Replace
	\[
	f\ \longleftarrow\ (b/d)f-(a/d)v .
	\]
	This eliminates column $j$ and multiplies the class modulo the pivot rows by a unit at every $p>2N$. One may cancel any common divisor of the entries supported on primes at most $2N$. For a nonzero row of content $c$ the final such divisor is $c/\rho_{2N}(c)$. Retain the columns indexed by $J$.
	
	\begin{prop}\label{prop:reduced}
		If any set of residual rows so obtained gives a matrix of rank $r$ over $\F_p$, $p>2N$, then the rank hypothesis of Proposition~\ref{prop:single} holds.
	\end{prop}
	\begin{proof}
		The pivot rows have distinct leading positions and span a space of dimension $m-r$. No nonzero combination of them can be supported on $J$, by its largest pivot position. The residual rows therefore add $r$ independent directions, and all rows used belong to the span of the full family.
	\end{proof}
	
	The reduced computation begins with all $r-1$ residual rows from level three and the two indices $i=\ell,\ell+1$ from level four. If necessary, it adds up to three further indices at a time, stopping at $i=4r-1$ at the latest. Thus the first test has size $(r+1)\times r$. The first three levels can be evaluated on monomial multipliers, followed by multiplication by the coefficient matrices of the normalized $H_i$. At level four we project only the rows needed for the test.
	
	\section{The integer certificates}\label{sec:integer}
	We use the $44$ parameters
	\[
	\mathcal D=\{\ell:5\le\ell\le199,\ \ell\text{ prime}\}.
	\]
	For each $\ell$, either the fixed selection of Section~\ref{sec:rank} or the reduced matrix of Section~\ref{sec:compress} suffices to establish the required rank. We first describe the integer certificate common to both computations.
	
	\subsection*{One extra row}
	\begin{lem}\label{lem:cramer}
		Let $B_0$ be a square integer matrix of size $a$ with $D=\det B_0\ne0$, and $v$ a further row. Suppose
		\[
		B_0^{\mathtt T} z=\delta v^{\mathtt T},\qquad z\in\mathbb Z^a,\quad
		\delta\in\mathbb Z_{>0},\quad \gcd(\delta,z_1,\ldots,z_a)=1.
		\]
		Then $\delta$ divides $D$, and the positive gcd of the maximal minors after appending $v$ is $|D|/\delta$.
	\end{lem}
	\begin{proof}
		Let $D_i$ be the determinant obtained by replacing row $i$ of $B_0$ by $v$. Multilinearity gives $\delta D_i=Dz_i$. Thus $\delta$ divides $D\delta$ and every $Dz_i$, whence $\delta\mid D$ by primitivity. Up to signs the maximal minors are $D,D_1,\ldots,D_a$. Factoring out $D/\delta$ leaves the primitive list $\delta,z_1,\ldots,z_a$.
	\end{proof}
	
	With several extra rows, it suffices to check
	\begin{equation}\label{eq:residual}
		\rho_{2N}\bigl(\gcd(|D|,|D|/\delta_1,\ldots,|D|/\delta_s)\bigr)=1 .
	\end{equation}
	Indeed, for each $p>2N$ some minor in the tested families is nonzero modulo $p$. This is sufficient even though minors involving two extra rows have been omitted. The case $s=0$ uses $|D|$ alone. The integer equation checks a proposed solution. Computing $D$ requires a separate determinant calculation.
	
	\subsection*{Construction over the integers}
	Both implementations use the following recurrence. At level $t$ let $W(X)$ be the whole multiplier, including the filter. To produce $(-1)^t\Phi(WF_t)$ put
	\[
	c_j=(-1)^j\left(\binom{t+j}{2j}+\binom{t+j-1}{2j}\right),\qquad
	B_j(u)=c_j[X^u]\bigl(W(X)(X-4)^j\bigr).
	\]
	Start above $t+\deg W$ with zeros. For $u$ decreasing from this bound to zero use
	\[
	\begin{aligned}
		B_t(u)&=(-1)^t[X^u]\bigl(W(X)(X-4)^t\bigr),\\
		B_j(u)&=4B_j(u+1)-
		\frac{(2j+1)(2j+2)}{(t+j)(t-j)}B_{j+1}(u+1)
		&&(0\le j<t).
	\end{aligned}
	\]
	The second line follows by expanding the extra factor $X-4$ at index $u+1$ and using $c_j/c_{j+1}$. The indicated division after multiplication is exact. At total degree $t+u$ in the squared variables insert the term $B_j(u)X^{t+u-j}Y^j$ for each $j$. These insertions sum to $(-1)^tWF_t$.
	
	At each descending degree combine coefficients after sorting the three exponents $a\ge b\ge c$, using permutation invariance of $\Phi$. A pure power contributes to the output. Otherwise two successive steps of $\Phi$ give
	\[
	X^aY^bZ^c\longmapsto
	\begin{cases}
		2X^{a-1}Y^{b-1}(X+Y+Z),&c=0,\\
		X^{a-1}Y^{b-1}Z^{c-1}(X+Y+Z)^2,&c>0 .
	\end{cases}
	\]
	Both rules lower the degree in $X,Y,Z$ by one. Continue to degree zero, without new insertions below $t$. Lemma~\ref{lem:upper} justifies padding by zeros after $X^t$. Before projection one can check the constant term and the low-coefficient identity in Lemma~\ref{lem:dual}. All rank tests use only the coefficients from $X^3$ through $X^N$.
	
	\subsection*{The finite computation}
	For the fixed selection take $W=X^bG_k$. For each signed row of positive content $c$, divide by $c/\rho_{2N}(c)$. Use the first $m$ normalized rows as $B_0$ and the last row as $v$. The last pair is $(k,b)=(4,\ell+1)$. Clear the denominators of the rational solution and divide out the common gcd, choosing $\delta>0$. Verify the primitive equation over $\mathbb Z$. The divisibility $\delta\mid D$ used by the determinant routine follows from the multilinearity argument in the proof of Lemma~\ref{lem:cramer} even before nonvanishing is tested.
	
	\begin{prop}[Finite rank computation]\label{prop:computed}
		For every $\ell\in\mathcal D$ the rows of Proposition~\ref{prop:single} have rank $m$ in every characteristic $p>2N$.
	\end{prop}
	\begin{proof}
		The fixed selection has $16\,844$ rows over the $44$ parameters. The result of the original fixed-row computation is, for each parameter,
		\[
		D\ne0,\qquad |D|=\delta F,\qquad \rho_{2N}(F)=1 .
		\]
		For $u>0$ write $\lambda(u)=1+\lfloor\log_2u\rfloor$. The following bit lengths provide checks on intermediate values for the chosen normalization.
		\[
		\begin{array}{r|rrr}
			\ell& \lambda(|D|) & \lambda(\delta) & \lambda(F)\\ \hline
			5&370&157&214\\
			11&2131&1124&1008\\
			97&190457&110470&79987\\
			179&655421&382322&273100\\
			181&670245&390436&279809\\
			191&746659&436780&309880\\
			193&762473&446271&316202\\
			197&794777&465232&329546\\
			199&811126&474837&336290
		\end{array}
		\]
		All tests use the full integers. The driver \code{part2/verify.py} calls
		the program built from \code{kernel\_checked.cpp} to generate the rows.
		The projection program computes $D$ by calling the FLINT routine
		\code{fmpz\_mat\_det\_modular\_given\_divisor} with divisor $\delta$ and proof flag $1$.
		A separate GMP program checks the primitive equation and the quotient
		on the supplied rows and determinant. It neither generates rows nor
		recomputes $D$. The driver checks that $\rho_{2N}(F)=1$. By Lemma~\ref{lem:cramer} at least one maximal minor is a unit modulo each $p>2N$. All row normalizations are invertible there.
	\end{proof}
	
	\subsection*{Verification using the reduced matrices}
	The $44$ certificates produced by \code{NEW3} concern the reduced matrices of Section~\ref{sec:compress}. By Proposition~\ref{prop:reduced}, they give a second way to prove Proposition~\ref{prop:computed}. The two procedures can select different subspaces at level four. The bit lengths in the table refer only to the fixed selection.
	
	\emph{Generation.} The program \code{reduced/new3.py} generates the matrices using the row kernel compiled from \code{reduced/kernel.cpp}. Modular elimination serves only to select $r$ rows. The program computes the determinant over $\mathbb Z$ and checks \eqref{eq:residual} using further rows as needed. Failure to find a certificate is inconclusive. Each record contains the entire reduced matrix, the indices in $J$, the row indices of the square block, $|D|$ and, for each extra row used, its index and the primitive pair $(\delta,z)$.
	
	\emph{Verification.} If \code{RUN} contains the $44$ records, the command
	\begin{center}
		\code{python3 reduced/verify\_new3.py RUN}
	\end{center}
	recomputes the determinants from the stored matrices, checks the primitive equations and requires every residual in \eqref{eq:residual} to equal one. The option \code{-{}-bareiss} selects fraction-free elimination in Python. The option \code{-{}-full} changes only the output, printing the relevant integers in hexadecimal in place of their bit lengths.
	
	\emph{Origin of the entries.} The preceding command checks the rank of the matrices supplied to it. To compare them with a fresh computation, regenerate the records in a separate directory \code{REPLAY} and run
	\begin{center}
		\code{python3 reduced/verify\_new3.py RUN -{}-compare REPLAY}
	\end{center}
	as described in \code{anc/reduced/verification.txt}. This compares every matrix entry and the certificate data. An independent check of the construction itself requires deriving the rows from the formulae of Sections~\ref{sec:rank}--\ref{sec:integer}.
	
	\section{The congruence sieve and the small graphs}\label{sec:sieve}
	The largest value of $2N$ is $1592$. We check all primes from $5$ through $1784$ directly. Every larger prime satisfies the size conditions for all $44$ parameters.
	
	\subsection*{Direct search on small graphs}
	For fixed $x,y$ the equation for $z$ is quadratic. Therefore the exact target size of the graph is
	\[
	|X^*(p)|=p^2-1+\sum_{x,y\in\F_p}
	\chi_p\bigl(x^2y^2-4(x^2+y^2)\bigr),
	\]
	where $\chi_p(0)=0$ and the subtraction removes the origin once. The program enumerates the solutions and starts a breadth-first search at the first nonzero solution found. Each newly reached vertex is entered once, using precisely $R_x,R_y,R_z$. The three moves preserve the equation and fix the origin, so agreement with the target count proves transitivity. For the $274$ primes from $5$ to $1783$ the counts agree prime by prime, with total $262\,423\,336$ vertices.
	
	\subsection*{Allowing both signs independently}
	Put $p=2x+1$. The odd integers in $(1784,10^{68}]$ correspond to
	\[
	L=892\le x\le U=5\cdot10^{67}-1.
	\]
	For each $\ell$, \eqref{eq:exception} allows $x\equiv0$ or $-1\bmod\ell$. Put
	\[
	M=\prod_{\ell\in\mathcal D}\ell,\quad u_\ell=M/\ell,\quad
	c_\ell=\bigl[-u_\ell(u_\ell^{-1}\bmod\ell)\bigr]_M ,
	\]
	where $[\,\cdot\,]_M$ is the least nonnegative residue. Each $c_\ell$ represents $-1$ at $\ell$ and zero at all other parameters. By the Chinese remainder theorem the admissible classes are precisely the subset sums of these $44$ integers modulo $M$.
	
	Split the ordered set of primes into two halves of $22$ and form the two lists $A,B$ of subset sums modulo $M$, including both empty sums. Sort $B$. For $a\in A$ put $r_a=[L-a]_M$ and choose $b$ as the first entry of $B$ at least $r_a$, returning to the first entry of $B$ if there is none. For any $b'\in B$, the least integer at least $L$ in the class of $a+b'$ is $L+[b'-r_a]_M$. Our choice minimizes this expression, also in the case of wraparound. Denote the minimum for this $a$ by $x_a$. With $2^{22}$ entries in each list the result is
\begin{equation}\label{eq:sievetest}
	\begin{aligned}
		2\min_{a\in A}x_a+1
		&=137959882423326935963783370360713596\cdot10^{33}\\
		&\quad{}+687462762963800236920911513478879>10^{68}.
	\end{aligned}
\end{equation}
	This is the least admissible odd integer above $1784$, irrespective of primality.
	
	\subsection*{Reproducing the three tests}
	The fixed-row build uses $64$-bit Linux, Python $3.11$ or later, a C++17 compiler, GMP with its C++ interface, and FLINT with development headers (reference version $3.4.0$). Run \code{sh build.sh} in the ancillary directory and change to the new sibling directory \code{markoff-build}. Each command below must exit successfully.
	\begin{itemize}\raggedright
		\item \code{python3 -u verify.py rank -{}-export records} requires \code{All 44 ranks PASS}. The export keeps the matrices, primitive solves, exact determinants, quotients, residuals and hashes. The field \code{q} in the program denotes $\delta$.
		\item \code{python3 -u verify.py graphs} requires \code{Graphs PASS through 1784}, with the prime and vertex totals given above.
		\item \code{python3 -u verify.py crt} requires \code{CRT PASS} and the integer in \eqref{eq:sievetest}.
	\end{itemize}
	The reduced test of Section~\ref{sec:integer} can replace the first command. The file \code{anc/README.txt} gives the build instructions and describes the two procedures.
	
	\begin{proof}[Proof of Theorem~\ref{thm:finite}]
		The direct search treats the primes at most $1784$. An exceptional prime $1784<p\le10^{68}$ would satisfy \eqref{eq:exception} for every $\ell\in\mathcal D$ by Propositions~\ref{prop:computed} and~\ref{prop:single}. Its integer $(p-1)/2$ would lie in $[L,U]$, contradicting \eqref{eq:sievetest}.
	\end{proof}
	
	\begin{cor}\label{cor:all}
		For every prime $p\ge5$ the Markoff graph on $X^*(p)$ with the three Vieta moves is connected.
	\end{cor}
	\begin{proof}
		Theorem~\ref{thm:finite} reaches $10^{68}$, while Theorem~\ref{thm:main} applies from $3\cdot10^{67}$ onwards. The intervals overlap.
	\end{proof}
	
	\nopagebreak[4]
	Qiyue Tang pointed out that the parameter $\ell=199$ can be omitted in the proof of Corollary~\ref{cor:all}. With the remaining $43$ parameters, the sieve leaves just twelve odd integers $n$ in the interval $(1784,3\cdot10^{67})$, each of which satisfies $2^{n-1}\not\equiv 1\pmod n$ and is therefore composite.
	
	\appendix
	\section{Finite arithmetic comparisons}\label{app:cert}
	
	The numerical estimates in Part~I reduce to finitely many local
	maxima and a comparison of logarithms. From the ancillary directory
	\code{anc/}, run
	\begin{center}
		\code{python3 part1/verify\_part1\_v1.py}
	\end{center}
	with Python~3.10 or later. The program uses only the standard library. It works with integers and fractions, interpreting all terminating decimals as rationals. We give the cutoffs, the error bounds and the comparisons in the order in which they enter the estimates.
	
	\subsection*{Cutoffs for the local maxima}
	For the preliminary product in \eqref{eq:cube}, the ratio of successive candidates for $c_\ell$ is largest at the first step. Indeed, the
	increment of the sum in parentheses decreases while the sum increases.
	The first ratio is at most $\ell^{-14/125}(2-\ell^{-1/3})$.
	At the cutoff $256$ we have
	\[
	2-256^{-1/3}<59/32<256^{1/9}<256^{14/125},
	\]
	since $256<(32/5)^3$, $(59/32)^3<63/10$ and $(63/10)^3<256$.
	For $x\ge\log256$ the derivative of
	$e^{14x/125}-2+e^{-x/3}$ exceeds $14/125-1/18>0$.
	Thus every prime $\ell\ge256$ contributes exactly one.
	
	The products in Sections~\ref{sec:osc} and~\ref{sec:fourier}
	require only primes below $1024$. To see this, first take $\ell\ge1024$
	and put $x=\log\ell$, $q=\ell^{-\rho}$, with $\rho=1/3+1/170$ and
	$\nu=3/500$. Since $x\ge6$,
	\[
	\frac{e^{\rho x}-1}{x(1+\nu x)}
	\ge \frac{\rho+\rho^2x/2+\rho^3x^2/6}{1+\nu x}
	>\frac{41}{8000\nu}.
	\]
	The middle expression increases with $x$, since $\rho/2>\nu$,
	and substitution of $6$ gives the strict inequality. Consequently
	\[
	1-B_\ell(1)=\frac{41x^2}{8000(e^{\rho x}-1)}
	\le\frac{\nu x}{1+\nu x},
	\qquad B_\ell(1)\ge e^{-\nu x}\ge q.
	\]
	The recurrence for $B_\ell$ gives
	\[
	B_\ell(j+1)-B_\ell(1)B_\ell(j)
	=(B_\ell(1)-q)(1-B_\ell(j))\ge0.
	\]
	Induction now yields $B_\ell(j)\ge\ell^{-\nu j}$, so $D_\ell(a)=1$
	for all $a$.
	
	For these primes the triangle inequality and $B_\ell(j)\le1$ bound
	the local expression at exponent $a$ by
	$\ell^{-\xi a}\sum_{j=0}^a\ell^{-sj}$. This majorant starts at one
	and has successive ratios at most $\ell^{-\xi}(1+\ell^{-s})$.
	It suffices to check
	\[
	1024^{-\xi}(1+1024^{-s})<1
	\quad\text{for}\quad
	(s,\xi)=(1/170,0.0976),\ (0.07,0.074),
	\]
	since these are the smallest relevant exponents and the bound decreases
	with $\ell$. The power bounds below verify both inequalities.
	
	Trial division supplies the $172$ primes below $1024$.
	For each retained prime all three calculations admit the same
	majorant at exponent $a$,
	\[
	H_\ell(a)=1.03(a+1)\ell^{-0.074a}.
	\]
	Indeed, all summands have modulus at most one before normalization,
	and \eqref{eq:osc-local} gives $D_\ell(a)^{-1/3}<1.03$.
	The program includes $a=0$ with value one and stops just before the
	first positive $a$ for which its upper bound for $H_\ell(a)$ is below
	one. It checks that such an $a$ occurs by $128$ for every retained prime.
	Since $H_\ell(0)>1$ and the successive ratios of $H_\ell$ decrease,
	all later exponents can be discarded. This argument applies even when
	the modulus of the complex sum oscillates.
	
	\subsection*{Real powers and logarithms}
	Use the grid $Q^{-1}\mathbb Z$ with $Q=10^{16}$. For a positive
	integer $n$ and a positive rational exponent $a/b$, bisection gives
	the integer $m$ such that
	\[
	m^b n^a\le Q^b<(m+1)^b n^a.
	\]
	Thus $m/Q$ and $(m+1)/Q$ enclose $n^{-a/b}$. Exponent zero gives
	one exactly. In repeated multiplication of positive upper bounds,
	round each product upwards to the grid.
	
	For $x=2^h y$ with $1\le y<2$, approximate $\log x$ by
	$h\Lambda(2)+\Lambda(y)$, where for $1\le y\le2$ and $z=(y-1)/(y+1)$,
	\[
	\Lambda(y)=2\sum_{j=0}^{29}\frac{z^{2j+1}}{2j+1},
	\qquad 0\le\log y-\Lambda(y)\le\frac{2(1/3)^{61}}{61(1-1/9)}.
	\]
	The upper error bound times $1001$ is less than $1/Q$.
	The program checks $|h|\le1000$ and, with
	$m=\lfloor Q(h\Lambda(2)+\Lambda(y))\rfloor$, uses the interval $[(m-1)/Q,(m+2)/Q]$.
	
	\subsection*{Coefficients and phases}
	For the oscillatory product we need lower bounds for $B_\ell(j)$.
	The quantity subtracted from one is
	\[
	f_j(x,q)=\frac{41}{8000}\frac{x^2}{1-q}\sum_{h=1}^j q^h,
	\qquad x=\log\ell,\quad q=\ell^{-\rho}.
	\]
	It is nondecreasing in both variables. On $0\le x\le7$, $0\le q\le0.81$, which includes the upper endpoints used here, both partial derivatives are bounded by $100$. Indeed, extending the sum to infinity bounds
	the two derivatives by those of $(41/8000)x^2q/(1-q)^2$.
	Substituting the upper endpoints in $f_j$ and rounding $1-f_j$ down
	therefore gives a lower bound $\underline B_\ell(j)$ with error at
	most $(3\cdot100+100+1)/Q$. The program checks
	$\underline B_\ell(j)>0.955$.
	For the upper endpoint $w$ of the interval for $\ell^{-\nu}$ it forms
	\[
	d_a=\min_{0\le j\le a}\frac{\underline B_\ell(j)}{w^j}
	\le D_\ell(a).
	\]
	The least integer $m$ with $m^3d_a\ge Q^3$ then gives the upper
	bound $m/Q$ for $D_\ell(a)^{-1/3}$.
	
	For $j\ge1$ put $c_j=(1-\ell^{-\gamma})\ell^{-sj}$ and set $c_0=1$.
	Use $(s,\gamma)=(1/170,1/3)$ for the preliminary and oscillatory
	products and $(0.07,1)$ for the Fourier products.
	Substitute the upper endpoint for $\ell^{-\gamma}$ and the lower
	endpoint for $\ell^{-s}$, take the $j$th power of the latter exactly,
	and round the resulting coefficient down. The error is at most
	$(j+2)/Q$ since $|r^j-r'^j|\le j|r-r'|$ on $[0,1]$.
	
	The basic angles are $\log\ell/10$ and $\log\ell/8$.
	For each angle use the lower endpoint for $\log\ell$ and take ten
	terms of each of the sine and cosine series. Both angles lie in $[0,1]$,
	so each remainder is bounded by $1/20!<1/Q$. The phase changes by at
	most $3/(8Q)$ in complex modulus when the logarithm is replaced.
	Rounding both coordinates down thus gives a basic rotation with error
	at most $(3/8+2\sqrt2)/Q<4/Q$. The opposite phase is obtained by
	conjugation, which leaves the modulus of the sum unchanged.
	After $r$ multiplications, each followed by rounding both coordinates
	down, the error satisfies
	\[
	E_0=0,\qquad E_{r+1}\le(1+4/Q)E_r+6/Q,
	\qquad E_r\le7r/Q\quad(0\le r\le1400\cdot128).
	\]
	The last bound follows by induction since $28r/Q\le1$ in this range.
	
	In the complex sums the products of the rounded factors are accumulated
	exactly. For a summand containing $c_j$, $B_\ell(a-j)$ and a phase of
	index $r$, the error is at most $(j+2+401+7r)/Q$. To see this,
	replace the two real factors first, keeping the phase exact, and then
	replace the phase. Both real approximations lie in $[0,1]$.
	The same estimate covers sums without a damping factor or a phase.
	There are at most $129$ summands. The program uses the integer square root to round the complex modulus up to within one grid unit and adds $10^{-7}$ to every local sum or modulus of positive exponent. This suffices since
	\[
	\frac{129(7\cdot1400\cdot128+10^5+10)}{Q}<10^{-7}.
	\]
	
	\subsection*{Combining the local bounds}
	Apply the normalizing powers to these upper bounds, take the maximum
	at each prime and multiply, rounding upwards. For \eqref{eq:osc-cert}
	use the four resulting rational bounds as
	\[
	\mathcal P_0(0.115),\quad\mathcal P_0(0.105),\quad
	\mathcal P_1(0.1056),\quad\mathcal P_1(0.0976).
	\]
	In particular, the same rational number $B=\mathcal P_h(\tau_h)$
	occurs twice in $U_h$. For the two normalized factors $x,y$ in
	Section~\ref{sec:osc}, $(B-x)(B-y)\ge0$ gives $x+y\le B+xy/B$
	directly. No monotonicity in $B$ is required.
	
	For every $0\le k\le1400$, minimize the six upper bounds for
	$L_0^{-(\sigma-\xi)}(1+M_k(\xi))$ over $\xi\in\mathcal T$.
	In $T_k$ use the integer square root to round each square root in the
	denominator down. Round each product $Q_kT_k$ upwards before summing,
	counting $k=0$ once and $k>0$ twice. For both terms in
	\eqref{eq:fourier-tail} use $\pi>3.14$, obtained by taking the
	first four terms of each alternating series in
	$\pi/4=\arctan(1/2)+\arctan(1/3)$.
	
	\subsection*{Numerical bounds}
	The program reports the following upper bounds as fractions. We give
	their terminating decimal expansions.
	\[
	\begin{array}{lr}
		\toprule
		\text{Quantity}&\text{Upper bound}\\
		\midrule
		\text{One plus the product in \eqref{eq:cube}}&47.78590113\\
		U_0+uL_0^{-0.0094}U_1&36.526173\\
		1+M_0(\sigma)&598.359902\\
		\text{First term of \eqref{eq:fourier-tail}}&22.793837\\
		\text{Second term of \eqref{eq:fourier-tail}}&0.969375\\
		\bottomrule
	\end{array}
	\]
	The first entry is below $48$. The second proves \eqref{eq:osc-cert}
	by the rational comparison
	\[
	(25/162)(36.526173)^3<(19.7)^3.
	\]
	The third is below $610$ and the last two sum to
	$23.763212<24.25$, proving \eqref{eq:fourier-cert}
	and \eqref{eq:fourier-tail}.
	
	Finally take $P=3\cdot10^{67}$ and $E'=(1+10^{-4})E$ as in
	Section~\ref{sec:end}. Using the lower endpoint for $\log P$ and
	the upper endpoints for the three logarithms subtracted from it gives
	\[
	\log P-\log(25/2)-b\log E'-\kappa\log((P+1)/2)
	\ge 0.013581>0.0135.
	\]
	The enlargement of $E$ here is separate from the factor $1+10^{-4}$
	used to bound $(c_t^\star)^3$ in Section~\ref{sec:fourier}.

	\section{A torsion bound and the genus-one calculation}\label{sec:cz}
	
	This appendix, which is not needed for the proof of Baragar's conjecture, has two purposes.
	First, we give a further application of the diamond Wronskian method developed in Section~\ref{sec:wronskian}.
	For nonparabolic target traces, we obtain an independent proof of the bound of Eddy, Fuchs, Litman, Martin and Tripeny \cite[Lemma~2.1]{EFLMT} on the number of distinct first coordinates, with a smaller constant in the cube-root term.
	Second, we identify the fourth boundary point of the plane cubic and explain why applying the Corvaja--Zannier theorem directly to this curve gives a weaker estimate.
	
	Let $p$ be odd, let $k=\K$ and fix $a,b\in k^\times$ with $ab\ne1$.
	We consider a two-coefficient version of the torsion problem in
	\cite[Section~4, p.~190, (62)]{BGS}. We count ordered pairs first and then pass to first
	coordinates. The distinction matters at the parabolic target traces.
	
	\begin{lem}\label{lem:ordinary}
		For positive integers $i,j$ with $p\nmid ij$, let $S(i,j)$ be the
		number of pairs $(u,v)\in(k^\times)^2$ such that
		\[
		au+b/u=v+1/v,\qquad u^i=v^j=1.
		\]
		Then
		\[
		S(i,j)\le\max\{3(4ij)^{1/3},\,12ij/p\}.
		\]
	\end{lem}
	
	\subsection*{Two bounds on the quotient}
	On Tang's rational quotient the parameter $\zeta=u/v$ determines
	both squares,
	\[
	X=u^2=\frac{\zeta(\zeta-b)}{a\zeta-1},\qquad
	Y=v^2=\frac{\zeta-b}{\zeta(a\zeta-1)}.
	\]
	Work on $\mathbb P^1_k\setminus\{0,b,1/a,\infty\}$.
	For positive integers $t,e$ with $p\nmid te$, put $U=X^t$, $W=Y^e$
	and let $G=G(t,e)$ be the sum, over common zeros of $U-1$ and $W-1$
	on this open set, of their smaller vanishing order. The degrees give
	$G\le2\min(t,e)$. Set $T=te$ and $B=(2T)^{1/3}$.
	
	\begin{lem}\label{lem:both}
		For all such $t,e$, with no size restriction relative to $p$, we have
		\begin{equation}\label{eq:B-dual}
			G\le\max\{3B,16T/p\},\qquad
			G\le\max\{(18/5)B,12T/p\}.
		\end{equation}
	\end{lem}
	
	\begin{proof}
		With $H_0=1$ and $\alpha_1=1$, the argument of
		Lemma~\ref{lem:diamond} gives
		\begin{equation}\label{eq:B-simple}
			G\le 4R/N+N-1
		\end{equation}
		whenever $N\ge1$ is an integer, $0<R<T$, $4R\le p$ and some
		translate of $t|r|+e|s|\le R$ contains at least $N+1$ lattice points.
		We will use this last condition directly for small $p^2/T$.
		
		Indeed, the area in Lemma~\ref{lem:diamond} serves only to supply
		the points. Choose $N+1$ of them and translate one to the origin.
		The monomials $U^rW^s$ are independent over $k(\zeta^p)$.
		To recall why, evaluate a putative relation first in an indeterminate
		$Z$ over this field. After clearing Laurent powers, its $W$-degree
		is at most $2R/e<2t$, so Lemma~\ref{lem:power} rules out an identity
		in $Z$. The original Laurent sum has pole degree at most
		$2\lfloor2R\rfloor<p$, even
		when $4R=p$, since $p$ is odd. Vanishing at $Z=\zeta$ would require
		a zero of degree $p$. Imposing the single condition of vanishing
		at $(U,W)=(1,1)$ thus leaves $N$ independent functions.
		The sum of the four boundary maxima is at most $4R$, and the
		Wronskian estimate gives $NG\le4R+N(N-1)$.
		
		We may assume
		\[
		3B<2\min(t,e),\qquad \max(t,e)<p/6.
		\]
		Otherwise $G\le2\min(t,e)$ gives either $G\le3B$ or $G\le12T/p$,
		each sufficient for both assertions. Now $3B<2\sqrt T$ implies
		$B>9/2$, and $M=p^2/(8T)>9/2$.
		
		If $M<6$, the diamond of radius $R=\max(t,e)$ contains
		\[
		(0,0),\qquad(\pm1,0),\qquad(0,\pm1).
		\]
		Here $\min(t,e)>1$, so $R<T$, and $4R<p$. Taking $N=4$ in
		\eqref{eq:B-simple} gives
		\[
		G\le R+3<p/6+3<p/4<12T/p.
		\]
		Indeed $p>6\sqrt T>36$ and $M<6$ gives $T>p^2/48$.
		
		For $M\ge6$ take
		\[
		N=\min\{\lceil B\rceil,\lfloor M\rfloor-1\},
		\qquad R=\sqrt{(N+1)T/2}.
		\]
		Then $N\ge5$, $N+1\le M$ and $N+1<B+2<2T$. Hence $4R\le p$
		and $R<T$. Averaging over translations gives the required lattice
		points since the area is $2R^2/T=N+1$.
		If $N=\lceil B\rceil$, put $\delta=N-B\in[0,1)$. Concavity of
		the square root gives
		\[
		4R=2B^{3/2}\sqrt{N+1}\le2B^2+B(1+\delta)
		\le N(2B+1-\delta),
		\]
		where the last difference is $\delta(1-\delta)$. Substituting into
		\eqref{eq:B-simple} gives $G\le3B$.
		
		It remains to consider $N=\lfloor M\rfloor-1<B$. Write $r=B/N>1$.
		Dividing \eqref{eq:B-simple} by $T/p$ gives
		\begin{equation}\label{eq:B-ratio}
			\frac G{T/p}\le\frac{8\sqrt{M(N+1)}}N+
			\frac{4(N-1)\sqrt M}{B^{3/2}}
			<8+\frac{12}{N}+\frac4{r^{3/2}}.
		\end{equation}
		Here $M<N+2$, $\sqrt{(N+2)(N+1)}\le N+3/2$ and
		$(N-1)^2(N+2)=N^3-3N+2<N^3$.
		The right side is at most $8+12/5+4<16$. For $r\ge2$ it is at
		most $8+12/5+\sqrt2<12$, giving both bounds. For $1<r<2$ divide
		\eqref{eq:B-simple} by $B$ instead. Then
		\[
		\frac GB\le2\sqrt{r(1+1/N)}+\frac{1-1/N}{r}
		\le2\sqrt{6r/5}+\frac1r\le2\sqrt{12/5}+\frac12<\frac{18}{5}.
		\]
		The function $2\sqrt{6r/5}+1/r$ increases on $[1,2]$, since its
		derivative has the sign of $\sqrt{6/5}\,r^{3/2}-1$.
		This proves the second bound in the remaining case.
	\end{proof}
	
	\begin{proof}[Proof of Lemma~\ref{lem:ordinary}]
		Set
		\[
		t=\frac{i}{\gcd(i,2)},\qquad e=\frac{j}{\gcd(j,2)}.
		\]
		Every pair counted by $S(i,j)$ determines a common zero of $U-1$
		and $W-1$, since $i\mid2t$ and $j\mid2e$. Indeed, $\zeta=u/v$
		is finite and nonzero, and
		$(a\zeta-1)v^2=1-b/\zeta$ excludes $\zeta=b,1/a$ because $ab\ne1$.
		Using $\zeta$ itself keeps the two branches over the node
		$(X,Y)=(-b/a,-1)$ distinct.
		
		For each $\zeta$ there are just two possible lifts $(\zeta v,v)$,
		given by $v^2=Y(\zeta)$. They differ by simultaneous negation.
		If either $i$ or $j$ is odd, at most one lift satisfies both power
		conditions. Since $te\le ij$, the second estimate of \eqref{eq:B-dual}
		gives
		\[
		S(i,j)\le G(t,e)\le\max\{(18/5)(2ij)^{1/3},12ij/p\}
		\le\max\{3(4ij)^{1/3},12ij/p\},
		\]
		where the last comparison uses $(6/5)^3<2$.
		If both exponents are even, both lifts may contribute, but $te=ij/4$.
		Now the first estimate of \eqref{eq:B-dual} gives
		\[
		S(i,j)\le2G(i/2,j/2)\le\max\{3(4ij)^{1/3},8ij/p\}.
		\qedhere
		\]
	\end{proof}
	
	\subsection*{First coordinates with nonparabolic target trace}
	Write $S_{\rm reg}$ for the number of pairs counted by $S(i,j)$
	with $v+v^{-1}\ne\pm2$, equivalently $v\ne\pm1$.
	For fixed $u$, the quadratic in $v$ has reciprocal roots, and
	$v^j=1$ implies $(v^{-1})^j=1$. The two roots are distinct precisely
	under the stated exclusion. Thus the number of first coordinates in
	this restricted count is
	\[
	\frac{S_{\rm reg}}2\le
	\frac32\max\{(4ij)^{1/3},4ij/p\}.
	\]
	At either parabolic trace the involution $v\mapsto v^{-1}$ has a
	fixed point, so one cannot halve the unrestricted count.
	
	\subsection*{Comparison with the plane cubic}
	For comparison we apply the gcd estimate of Corvaja and Zannier \cite[Theorem~2, p.~1929]{CZ} directly to the original curve.
	Let $C$ be a smooth projective curve over $k$ and $f,g\in k(C)^\times$ multiplicatively independent modulo constants, with $df\ne0$ and $dg\ne0$. Let $S$ be the set of their zeros and poles, and put $\chi=|S|+2g(C)-2$. Then
	\begin{equation}\label{eq:CZ}
		\sum_{P\notin S}\min\{\ord_P(1-f),\ord_P(1-g)\}
		\le\max\left\{3(2\chi\deg f\deg g)^{1/3},
		\frac{12\deg f\deg g}{p}\right\}.
	\end{equation}
	
	In homogeneous coordinates $[X:Y:Z]$, with $u=X/Z$ and $v=Y/Z$,
	the projective closure of $au+b/u=v+1/v$ is
	\begin{equation}\label{eq:cubic}
		aX^2Y-XY^2-XZ^2+bYZ^2=0.
	\end{equation}
	A singularity in the torus would require $a=b/u^2$ and $v^2=1$.
	The equation would then give $au=v$, forcing $ab=1$.
	On $Z=0$ the equation reduces to $XY(aX-Y)=0$ with three distinct
	roots, so all three points at infinity are smooth and the intersections
	are transverse. The only affine point outside the torus is $[0:0:1]$,
	where the linear part is $-X+bY$. Hence the cubic is smooth, and it
	is irreducible since two distinct projective plane components would intersect. Its genus is one.
	
	It is worth noting that the projective linear change
	of coordinates
	\[
	\xi=b(aX-Y),\qquad
	\eta=b(ab-1)Z,\qquad
	\omega=X-bY
	\]
	puts the cubic into Legendre form
	\[
	\eta^2\omega=\xi(\xi-\omega)(\xi-\lambda\omega),
	\qquad \lambda=ab.
	\]
	Under this isomorphism the four boundary points
	correspond precisely to the four points of the
	$2$-torsion subgroup $E[2]=\{O,(0,0),(1,0),(\lambda,0)\}
	\cong C_2\times C_2$, where $E$ denotes the elliptic curve in Legendre form and $O$ is its point at infinity.
	
	The orders of $u$ and $v$ at these points are as follows.
	\[
	\begin{array}{c|rr}
		P&\ord_P(u)&\ord_P(v)\\\hline
		{[0:0:1]}&1&1\\
		{[1:0:0]}&-1&1\\
		{[0:1:0]}&1&-1\\
		{[1:a:0]}&-1&-1
	\end{array}
	\]
	At $[1:0:0]$, set $X=1$. Then $Y(a-Y+bZ^2)=Z^2$,
	so $Y$ has order two in the local parameter $Z$.
	At $[0:1:0]$, set $Y=1$ and use $X(1-aX+Z^2)=bZ^2$.
	At $[1:a:0]$ both numerators are units, and at the affine origin the tangent line is neither coordinate axis.
	
	Take $f=u^i$, $g=v^j$. The first two valuation vectors imply multiplicative independence modulo constants. Both differentials are nonzero since $u,v$ have simple zeros and $p\nmid ij$.
	The table gives $\deg f=2i$, $\deg g=2j$ and $\chi=4$.
	Each solution contributes at least one to the left side of
	\eqref{eq:CZ}, whence
	\[
	S(i,j)\le\max\{3(32ij)^{1/3},48ij/p\}.
	\]
	This is the nondegenerate case of \cite[Lemma~4.1]{Jiang}.
	For nonparabolic target traces the resulting bound on first coordinates is $\max\{3(4ij)^{1/3},24ij/p\}$.
	
	\begin{rem}
		To compare with \cite[Lemma~2.1, pp.~5--6]{EFLMT}, take
		\[
		a=\frac{s(r+r^{-1})}{r-r^{-1}},\qquad
		b=\frac{r+r^{-1}}{s(r-r^{-1})}
		\]
		for $r,s\in k^\times$, $r\ne\pm1$ and $r+r^{-1}\ne0$.
		Then $ab-1=4/(r-r^{-1})^2\ne0$.
		In addition to the three points listed in the proof of
		\cite[Lemma~2.1]{EFLMT}, the boundary contains $[1:a:0]$, a common
		pole of $u$ and $v$. Thus $\chi=4$. With these four boundary
		points and degrees $2i,2j$, the direct application of \eqref{eq:CZ}
		gives the estimate above.
		For $i=t$, $j=d$ and \emph{nonparabolic target traces},
		Lemma~\ref{lem:ordinary} gives an independent proof of a bound with
		the same linear term $6td/p$ and with $4td$ in place of $6td$
		under the cube root.
	\end{rem}
	
	\section*{Acknowledgements}
	
	The author thanks Qiyue Tang for sharing his work, for his
	generous offer to collaborate, and for arranging two detailed
	reviews of successive versions of the manuscript.
	For both reviews, Tang used GPT-6.3 Astra Ultra and
	GPT-6.2 Astra Ultra (OpenAI). The second review also
	included an independent recomputation of all 44 rank
	certificates using the two models in parallel.
	
	Tang's rational quotient, described in Section~\ref{sec:quotient},
	is the starting point for the Wronskian argument in
	Section~\ref{sec:wronskian}. His treatment of relations in
	characteristic $p$ also inspired the approach in
	Section~\ref{sec:rank}.
	
	The author used ChatGPT (GPT-6.2, OpenAI) to check the
	consistency of the proofs, to develop and optimize the
	computer programs, and to revise the English.
	The author has checked all the proofs and is solely
	responsible for the content of this paper.

\end{document}